\documentclass[a4paper,12pt,twoside]{article}
\usepackage{wiaspreprint}
\usepackage{microtype}
\usepackage{enumitem}
\usepackage{amsthm}
\usepackage{graphicx}
\usepackage{comment}
\usepackage{subcaption}
\usepackage{float}
\usepackage{xcolor}
\usepackage{tikz}
\usepackage{booktabs}
\usepackage{hyperref}
\hypersetup{
    colorlinks=true,
    linkcolor=blue,
    citecolor=red
    }
\usepackage{mathrsfs}
\usepackage{url}
\usepackage[normalem]{ulem}
\usepackage[tbtags]{amsmath}
\usepackage{amssymb}
\usepackage{cancel}
\newtheorem{theorem}{Theorem}
\newtheorem{proposition}[theorem]{Proposition}
\newtheorem{lemma}[theorem]{Lemma}
\newtheorem{corollary}[theorem]{Corollary}
\theoremstyle{definition}
\newtheorem{definition}[theorem]{Definition}
\newtheorem{remark}[theorem]{Remark}

\usepackage[style=alphabetic,backend=biber]{biblatex}
\newcommand{\Robert}[1]{\textcolor{blue}{#1}}

\newcommand{\ix}{\mathcal{X}}
\newcommand{\ust}{u_0}
\newcommand{\norm}[1]{\Vert \hspace{0.4mm} #1 \hspace{0.4mm} \Vert}
\newcommand{\mylog}{\ln}
\newcommand{\upardel}[1][\para]{{u}_{#1}^\delta}
\newcommand{\para}{\alpha}
\newcommand{\upara}[1][\para]{u_{#1}}
\newcommand{\fst}{f}
\newcommand{\fdelta}{f^\delta}
\newcommand{\for}{\quad \text{for} \ \ }
\newcommand{\proofend}{\qquad \endproof}
\newcommand{\pardel}{\para_\delta}
\newcommand{\mynu}{\nu}
\newcommand{\refeq}[1]{(\ref{eq:#1})}
\newcommand{\udel}{\upardel[\pardel]}
\newcommand{\upardeldel}{u_{\pardel}^\delta}
\newcommand{\Rpara}{e^{\tst A_\para}}
\newcommand{\Spara}{I-E_\para(t)}
\newcommand{\Spardel}{I-E_{\pardel}(\tst)}
\newcommand{\Sparakla}{(\Spara)}
\newcommand{\Spardelkla}{(\Spardel)}
\newcommand{\tst}{t_0}
\newcommand{\diff}{\mathrm{\hspace{2pt}d}}
\newcommand{\Mres}{M_2}
\newcommand{\MA}{M_A}

\newcommand{\MBeps}{M_{B, \varepsilon}}

\newcommand{\C}{\mathbb{C}}
\newcommand{\bnorm}[1]{\left \lVert \hspace{0.4mm} #1 \hspace{0.4mm} \right \rVert}
\newcommand{\clSec}[1]{\overline{\Sigma}_{#1}}
\newcommand{\oSec}[1]{\Sigma_{#1}}
\newcommand{\valp}{v_\para}
\newcommand{\RP}{\mathop{\mathbf{Re}}\mbox{}}
\newcommand{\IP}{\mathop{\mathbf{Im}}\mbox{}}
\newcommand{\rpmarg}[1]{\marginpar{\Robert{#1}}}

\newcommand{\E}{S}

\newcommand{\cc}{C}
\newcommand{\proofof}[1]{\textit{Proof of #1}.}
\newcommand{\proofofend}[1]{\hfill $\Box $ }
\newcommand{\proofofendjump}[1]{\hfill $\Box $ \\[5mm] }
\newcommand{\A}{B}

\begin{document}
\author[Luisa Plato, Robert Plato]{
 Luisa Plato\footnote{Weierstrass Institute \\
Anton-Wilhelm-Amo Str. 39 \\ 10117 Berlin \\ Germany \\
E-Mail: luisa.plato@wias-berlin.de	
}, 
Robert Plato\footnote{Department of Mathematics, University of Siegen\\
Walter-Flex-Str. 3 \\ 57068 Siegen \\ Germany \\
E-Mail: plato@mathematik.uni-siegen.de
}
}
\title{Regularization of backward parabolic equations in Banach spaces by a quasi-reversibility method}
\nopreprint{3346}	
\selectlanguage{english}		
\subjclass[+++SubjectClassification-Edition+++]{
47B12, 
47B01, 
35R25, 
47D06,  
35R30, 
47A52, 
}	
\maketitle
\begin{abstract}
    We consider the quasi-reversibility method based on the Yosida approximation for solving
    backward Cauchy problems $u' + Au = 0$ in Banach spaces.
    For sectorial operators $A$ of angle $\theta < \pi/4$, we show that the associated family of
    semigroups is uniformly bounded, give the bound explicitly, and prove that the method combined with an
    a priori parameter choice is a convergent regularization method.
    Under the moderate smoothness assumptions $u_0 \in \mathcal{D}(A)$ and
    $u_0 \in \mathcal{D}(A^2)$ on the initial state, we derive convergence rates.
    As an application, we verify that the backward heat equation in $L^p(\Omega)$ with Dirichlet
    boundary conditions on bounded $C^2$ domains fits into this framework for $p \in (4 - 2\sqrt{2}, 4 + 2\sqrt{2})$.
    Numerical experiments in one and two space dimensions illustrate the predicted convergence rates.
\end{abstract}
%
%

\section{Introduction}
\subsection{Mathematical problem, survey of methods}
The subject of this work is
the stable approximative solution of linear autonomous homogeneous Cauchy problems backward in time which is a longtime and active research topic in mathematics.
The most prominent example is the backward heat equation on a bounded domain $\Omega \subseteq \mathbb{R}^n$ with terminal time $\tst > 0$ which is given by
\begin{align}\label{eq:backward_heat}
    \partial_t u - \Delta u &= 0 \quad \text{in } \Omega \times (0, \tst), \\
    u(x, \tst) &= f(x) \quad \text{for } x \in\Omega,\\
    u(x, t) &= 0 \quad \text{on } \partial \Omega \times [0, \tst].
\end{align}
It is well known that the latter Cauchy problem is ill-posed in the sense of Hadamard, i.e.,
a small perturbation of the terminal data $f$ can lead to an arbitrarily large error in the solution
$u(x,0) = u_0(x)$ at the initial time $ t = 0 $.
In this paper, we more generally consider
the abstract Cauchy problem $ u^\prime(t) + A u(t) = 0, \, 0 < t \le \tst, \, u(\tst) = f $ backward in time,
where
$ A : \mathcal{D}(A) \subseteq \ix \to \ix $ is a closed linear operator in some Banach space $ \ix $, and $ f \in \ix $ denotes the given final data.
The corresponding forward Cauchy problem can be written in the form $ u^\prime(t) + Au(t) = 0, \, t > 0, \, u(0) = \ust $, 
where $ u_0 \in \ix $ denotes the searched-for initial value.
If $ -A $ is the infinitesimal generator of a strongly continuous semigroup $ S(t), \, t  \ge 0 $, then the solution to the forward Cauchy problem exists uniquely for any $ u_0 \in \ix $ and can be written in the form
$ u(t) = S(t) \ust, \, t \ge 0 $. Our subject, however, is the corresponding
inverse problem, and therefore we are interested in determining the initial value $ u(0)  = \ust \in \mathcal{X} $ from some given final value $ f = u(\tst) \in \mathcal{X} $ for  some $ \tst > 0 $, i.e., we need to solve the equation $ S(\tst) \ust = f $, where $ f $  may be given approximately only. This equation is ill-posed, in general, which means that its solution may either do not exist, be not unique or depends discontinuously on the final value $ f $.

Due to ill-posedness of the considered backward Cauchy problem $ S(\tst) \ust = f $, a regularization of the latter equation is needed. It is reasonable to consider approximations to $u_0$ of the form
$ \upara = T_\para(\tst) f, \, \alpha > 0 $,
where $ T_\para(t), \, t \ge 0 $,
denotes a $C_0 $-semigroup of operators
with infinitesimal generator
$ A_\para : \mathcal{D} \subseteq \ix \to \ix $, a linear operator
with a domain of definition
$ \mathcal{D} $ that is independent of $ \para $.
We require that $ A_\para $ approximates $ A $ for $ \para > 0 $ small, i.e.,
$ A_\para \to A $ as $ \para \to 0 $
strongly on $ \mathcal{D} \cap \mathcal{D}(A) $,
and then we may hope for $ T_\para(\tst) \to S(\tst)^{-1} $ strongly on the range $ \mathcal{R}(S(\tst)) $
as $ \para \to 0 $.
The latter property by definition makes $ \upara = T_\para(\tst) f, \, \para > 0 $, a regularization method. For an introduction to general regularization theory for linear ill-posed problems in Hilbert spaces, we e.g., refer to the textbooks \cite{Baumeister[87], Louis[89], Kirsch[96], Engl_Hanke_Neubauer[00]}.

Below, we present some examples for $A_\para$ that are investigated by the mathematical community. Note that additional assumptions are needed on $ A $ which, however, are not considered at this early stage of the paper.
\begin{enumerate}[label=(\alph*)]
\item
\label{it:qr_first}
One may consider the approximation $ A_\para = A-\para A^2: \mathcal{D}(A^2) \subseteq \ix  \to \ix, \, \para > 0 $.
For this setting, the approximations
$ \upara = T_\para(\tst) f $
obviously coincide with
$ \upara = \valp(0) $, where $ \valp(t) \in \ix, \, t \ge 0 $,
denotes the solution of the regularized final value problem
$ \valp^\prime(t) + (A - \para A^2) \valp(t) = 0, \, t > 0, \, \valp(\tst) = f $.
This method is known as quasi-reversibility method and is investigated e.g., in
\cite{Lions_Lattes[67],
Melnikova[95],
Chen_Hofmann_Zou[18]}.

\item
\label{it:qr_second}
Secondly, $ A_\para = A(I+\para A^b)^{-1}: \ix \to \ix, \, \para > 0 $, may also serve as a candidate for a regularization method, where $ b \ge 1 $.
We note that in this case, under appropriate conditions on $ A $ the operator $ A_\para $ is bounded and linear, and then we may write
$ T_\para(t) = e^{t A_\para} $ for $ t \ge 0 $, and thus
$ \upara =  e^{\tst A_\para} f $.
For this method, the approximations
can be written as
$ \upara = \valp(0) $, where $ \valp(t) \in \ix, \, t \ge 0 $,
denotes the solution of the well-posed final value problem
\begin{align}
\label{eq:qr_acp_backwards}
\valp^\prime(t) + \para A^b \valp^\prime(t) + A \valp(t) = 0, \quad 0 < t \le \tst, \qquad \valp(\tst) = f.
\end{align}
This is also known as quasi-reversibility method. For $ b = 1 $, this method is also denoted as the Sobolev equation backward in time, and this in fact is the subject of the present paper.
Pioneering work for $ b = 1 $ is done in
\cite{Gajewski_Zacharias[72],
showalter1974,
Ewing[75]}, and more recent results may be found in
\cite{huang_zheng_2005,Duc_Hao_Shishlenin[24]}.
Note that for the backward heat equation considered above,
method~(\ref{eq:qr_acp_backwards}) for $ b = 1 $ can be written as follows,
\begin{align*}
    \partial_t \valp - \Delta (I - \alpha \Delta)^{-1} \valp &= 0 \quad \text{in } \Omega \times  (0, \tst), \\
    \valp(x, \tst) &= f(x) \quad \text{for } x \in\Omega,\\
    \valp(x, t) &= 0 \quad \text{on } \partial \Omega \times [0, \tst].
\end{align*}

\item Another possible choice is $ A_\para = -\frac{1}{p\tst} \ln (S(p\tst) + \para I), \, \para > 0 $,
with some $ p \ge 1 $. This has been investigated, e.g. in \cite{Fury[19],Fury[20]}.

\item Finally we refer to
\cite{Chen_Hofmann_Zou[18]}, where a general class of operators $ A_\para = g_\alpha(A) $ is considered in a Banach space setting. It utilizes different functional calculus approaches and may be applied, e.g., to the
quasi-reversibility method  considered in item \ref{it:qr_first} above.
\end{enumerate}
\subsection{Outline of the paper}
In what follows, we consider the outline of the present paper.
As already mentioned above, our subject is the regularization of the
backward Cauchy problem in a Banach space $ \ix $.
More precisely, for given linear $ A: \mathcal{D}(A) \subseteq \ix \to \ix $, we approximately solve
$ u^\prime(t) + A u(t) = 0, \, t > 0, \, u(0) = \ust $
backward in time, i.e., determine $ \ust $ from some given, possibly perturbed, final data $ u(\tst) = f $.
For this purpose, we consider
the QR method introduced in item \ref{it:qr_second} above for the special case $ b = 1 $, i.e., for $ A_\para = A(I+\para A)^{-1} $.
In the following section,
we present the general framework needed
for the mathematical analysis of the QR method.
In Section~\ref{semigroup_properties}, we then consider the family of semigroups
$ E_\para(t) = e^{t A_\para} S(t), \, t \ge 0 $, in more detail, where
$ S(t), \, t \ge 0, $ again denotes the strongly continuous semigroup having
$ -A $ as its infinitesimal generator.
The basic ingredient is the boundedness of $ E_\para(t) $ uniformly in $ t \ge 0 $ and $  \para > 0 $, which in fact is obtained
for operators $ A $ satisfying a certain sectorial resolvent condition.
As an immediate consequence, we then obtain $ E_\para(\tst) \to I $ as $ \alpha \to 0 $ on $ \ix $, and in addition, estimates for the speed of convergence on $ \mathcal{D}(A^p) $ are obtained for the two cases $ p = 1 $ and $ p = 2 $.
In Section~\ref{parameterchoice}, we then apply these results to the regularization method $ \upardel =  e^{\tst A_\para} f^\delta $, allowing perturbations $ f^\delta \in \ix $ of the final data $ f \in \ix $ satisfying $ \Vert f^\delta -f \Vert \le \delta $ for $ \delta > 0 $ small.
An a priori parameter choice $ \para = \pardel $ is considered that yields
convergence $ \upardeldel \to \ust $ as $ \delta \to 0 $. Furthermore, convergence rates are provided under additional smoothness assumptions of the form $ \ust \in \mathcal{D}(A^p) $ for $ p \in \{1,2\} $.
In Section \ref{application},
we show that our theoretical results are applicable
in $ L^p $ spaces to the backward heat equation and some generalizations.
Finally, in Section~\ref{numerics},
results of some numerical experiments are shown that illustrate the presented convergence rates.

The innovations of the present work compared to the papers mentioned in item \ref{it:qr_second} above are pointed out in the following subsection.

\subsection{Main contributions}
\label{standout}
In the present work we consider a QR method
for solving ill-posed backward Cauchy problems in Banach spaces. The innovations and stand outs are as follows:
\begin{enumerate}[label=(\roman*)]
\item We consider moderate smoothness conditions on the searched-for initial state
$ u_0 = u(0) $, i.e., $ u_0 \in \mathcal{D}(A^p) $ for $ p = 1 $ and $ p = 2 $.
In contrast, in the existing literature,
often conditions
of the form $ u_0 \in \mathcal{R}(e^{- \tau A}) $
for some $ \tau > 0 $ are considered,
which in fact is a stronger smoothness assumption,
cf. e.g., \cite{Ames_Hughes[05], Duc_Hao_Shishlenin[24], Fury[13], Fury[19], Fury[21]}.

\item
The uniform boundedness of the semigroup system $ E_\alpha(t) $ is considered in detail e.g., in \cite{huang_zheng_2005}.
In the present paper, new proofs are presented
and an explicit bound for $ E_\alpha(t) $ is exploited.

\item The $ H^\infty $-calculus is a powerful Banach space tool to consider general classes both of regularization methods and smoothness conditions for the searched-for initial state of ill-posed backward Cauchy problems. We refer to \cite{Chen_Hofmann_Zou[18]} for a comprehensive analysis of this setting.
Here, we do not follow this approach and use semigroup theory only instead. 
This in fact requires only weaker assumptions on the operator $A$ and, in addition, allows us to present the analysis in a simpler form.
\item For our considered QR method, we introduce an a priori regularization parameter choice that balances the regularization term and the error propagation term
more accurately than other parameter choices considered in the relevant literature. 
Note, however, that this does not necessarily imply higher convergence rates.
\end{enumerate}


\section{General setting}
\label{general_setting}

Let $ A : \mathcal{D}(A) \subseteq \ix \to \ix $ be a closed linear operator
with dense domain $ \mathcal{D}(A) $.
We consider the abstract Cauchy problem
\begin{align}
\label{eq:ecp}
u^\prime(t) + A u(t) = 0, \quad t \ge 0, \qquad u(0) = \ust.
\end{align}
%
Let $ -A $ be the infinitesimal generator of a $C_0$-semigroup which is denoted by 
$ \E(t), \, t \ge 0 $. The solution of the initial value problem then can be written in the form
\begin{align}
\label{eq:u}
u(t) = \E(t) \ust, \quad t \ge 0.
\end{align}
Our subject is a corresponding inverse problem, i.e., for some $ \tst > 0 $,
determine $ u(0) \in \mathcal{X} $ from given noisy data $ f^\delta \in \mathcal{X} $ satisfying
\begin{align}
\label{eq:noise}
\norm{ f^\delta - f } \le \delta, \quad f := u(\tst) =  \E(\tst) \ust.
\end{align}
Let
\begin{align}
\label{eq:yosida}
A_\para = A(I+\para A)^{-1}, \quad \para > 0,
\end{align}
where $ \para $ is assumed to be small enough; the latter condition can be dropped after considering below sectorial conditions for the operator $ A $.  
The representation
\begin{align}
\label{eq:yosida_rep}
A_\alpha = \tfrac{1}{\alpha} I -  \tfrac{1}{\alpha} (I + \alpha A)^{-1},
\end{align}
shows that this operator is a bounded linear operator and thus
is the infinitesimal generator of a uniformly continuous group $ e^{t A_\alpha}, \, t \in \mathbb{R} $.
In addition, $ -A_\alpha $ is a reparametrized Yosida approximation of the operator $ -A $ and satisfies $ A_\para \to A $ strongly
on $ \mathcal{D}(A) $ as $ \para \to 0 $.
From this we may conclude that
\begin{align}
\label{eq:upardel}
\upardel = e^{\tst A_\alpha} f^\delta, \quad \alpha > 0,
\end{align}
may serve as a candidate for a regularization method.
This is known as quasi-reversibility method, QR method in short.
Starting point of the error analysis is the following decomposition into misfit term and noise propagation,
\begin{align*}
\ust - \upardel &=  \ust - \upara + \upara - \upardel
\nonumber \\
&=
(I -e^{\tst A_\alpha} \E(\tst) )\ust + \Rpara( \fst - \fdelta)
\end{align*}
and thus
\begin{align}
\norm{\ust - \upardel} \le
\norm{(I -e^{\tst A_\alpha} \E(\tst) )\ust} + \norm{\Rpara} \delta
\for \para > 0.
\label{eq:error-decomp}
\end{align}
In the following section, after introducing the notation 
and additional assumptions, some important results are presented which allow to proceed with a further estimation of (\ref{eq:error-decomp}).
For the following definition, we refer to 
\cite[Sec.~2.1]{Haase[06]}. As a preparation, we introduce the following sectors:
\[
  \oSec{\theta} := \{ 0 \neq \lambda \in \mathbb{C} : |\arg \lambda| < \theta \} \  \text{ for } 0 < \theta \le \pi,
  \qquad \oSec{0} =  (0,\infty),
\]
and then obviously $ \clSec{\theta} = \{ \lambda \in \mathbb{C} : |\arg\lambda| \le \theta \} $ for $ 0 < \theta \le \pi $
  and $ \clSec{0} =  [0,\infty) $, where for convenience we use the notation $ \arg 0 = 0 $.
\begin{definition}
We call a linear operator $B: \mathcal{D}(B) \subset \ix \to \ix $ \emph{sectorial of angle} $0 \le \theta < \pi$, if 
the spectrum $ \sigma(B) $ of $ B $ is contained in the closed sector $ \clSec{\theta} $,
%
and on the complemented sector the following resolvent estimate holds: for all $0 < \varepsilon < \pi-\theta$, there exists $\MBeps > 0$ such that
\begin{align}
    \norm{\lambda (\lambda - B)^{-1}} \leq \MBeps \quad \forall \lambda \in \mathbb{C}\backslash\clSec{\theta + \varepsilon}.
    \label{eq:resolvent_estimate_B}
\end{align}
\end{definition}
Obviously, a linear operator $B: \mathcal{D}(B) \subset \ix \to \ix $ is sectorial of angle $ \theta $ if and only if
\begin{align}
   \oSec{\pi-\theta} \subseteq\rho(-B), \quad \norm{(I + \lambda B)^{-1}} \leq \MBeps \quad \forall \lambda \in \clSec{\pi-\theta - \varepsilon}, \quad 0 < \varepsilon < \pi-\theta.
    \label{eq:resolvent_estimate_A}
\end{align}
It is well known that for sectorial operators $B$ of angle $\theta \in [0, \pi/2)$, the operator $-B$ generates a bounded holomorphic semigroup on the sector $\oSec{\pi/2-\theta}$, see for example \cite[Prop.~3.4.4]{Haase[06]}.

Throughout the remainder of the paper we will assume that $ A : \mathcal{D}(A) \subseteq \ix \to \ix $ is a closed linear operator with dense domain in a Banach space $ \ix $ that is sectorial of angle $\theta \in [0, \pi/4)$. From \eqref{eq:resolvent_estimate_A} we know that there exists constant $\MA \ge 1$ such that
\begin{align}
    \norm{(I + \lambda A)^{-1}} \leq \MA \quad \forall \lambda \in \clSec{3\pi/4},
    \label{eq:resolvent_estimate_A_3pi4}
\end{align}
simply by choosing $\varepsilon = \pi/4-\theta$ in (\ref{eq:resolvent_estimate_A}). 
We will show properties of the operator $A - A_\alpha$ for $\alpha > 0$ on the closed sector $\clSec{\pi/2}$ which will be used later to show that the semigroup generated by $-(A-A_\alpha)$ is bounded
uniformly in $ \alpha $, and we explicitly calculate the upper bound.

\section{Properties of the involved semigroups }
\label{semigroup_properties}
%
%
%
%
%
In the following we will show that $- (A - A_\para)$ is an infinitesimal generator of an analytic semigroup 
$ E_\para(t), \, t \ge 0 $, that is uniformly bounded in $\para> 0$.
We first show that the resolvent estimate for $A$ transfers in some sense to the approximation error $A - A_\alpha$.
We thereby restrict the considerations to the case $\alpha = 1$, since this eases up the notation. 
Later we show how this theorem is then easily extended to arbitrary $\alpha >0$.

As a preparation we note that the following identity holds for the Yosida approximation error on $ \mathcal{D}(A) $,
\begin{align}
\label{eq:diff_rep}
A - A_\para & = \para  A^2(I+\para A)^{-1}, \quad \para > 0.
\end{align}
\begin{theorem}[Resolvent estimate]\label{thm:res_est}
    The resolvent estimate \eqref{eq:resolvent_estimate_A_3pi4} for the operator $A $ transfers to $A - A_\alpha$ for $\alpha =1$ at least on smaller sector. That is for all $\lambda \in \overline{\Sigma}_{\pi/2}$
    it holds
    \begin{align}\label{eq:resolvent_est_approx}
        \norm{(I + \lambda A^2(I + A)^{-1})^{-1}} \leq \MA (2 + \MA).
    \end{align}
\end{theorem}
\proof
    For an arbitrary $\lambda \in \clSec{\pi/2} \setminus \{ 0 \}$ we can rewrite
    \begin{align}\label{eq:mu_expansion}
        I + \lambda A^2(I + A)^{-1} = (I + \mu_1 A) (I + \mu_2 A) (I + A)^{-1} 
    \end{align}
    where $\mu_1$ and $\mu_2$ are the roots of $\mu^2 - \mu + \lambda = 0$. 
    We then have $\mu_1 + \mu_2 = 1$ and $\mu_1 \mu_2 = \lambda$.
    For the invertibility of the left hand side, it is sufficient to show that $\mu_1$ and $\mu_2$ are contained in $ \clSec{3 \pi/4} \setminus \{ 0 \} \subseteq \rho(-A) $.
    We first note that $\mu_1$ and $\mu_2$ are not zero, respectively, since $\mu_1 \mu_2 = \lambda \neq 0$.
    Next we use a simple contradiction argument to show that
    $\mu_1$ and $\mu_2$ are both elements of $\clSec{3 \pi/4} $.
    For that, without loss of generality we may assume $\mu_1 \notin \clSec{3 \pi/4}$ and thus $|\arg\mu_1| > 3\pi/4$. We next show  by basic algebraic calculations
    that this implies $\RP\lambda < 0$, which in fact is a contradiction to $\lambda \in \clSec{\pi/2}$. 
    We first note that 
    $0 \le \tan(\pi-|\arg\mu_1|) < 1$. This follows from the strict monotonicity of the tangent function on the interval $[0,\pi/2)$ and the fact that $\tan(\pi/4) = 1$.
    Thus we have for $\mu_1 = x + i y$ that
    \begin{align*}
        \frac{|y|}{|x|} = \tan(\pi - |\arg\mu_1|) < 1 \implies |y| < |x|.
    \end{align*}
    Now, we estimate the real part of $\lambda$ using the fact that $\mu_1 - \mu^2_1 = \lambda$:
    \begin{align*}
        \RP\lambda 
        = \RP\mu_1 - \RP\mu_1^2 = x - (x^2 - y^2) = -x^2 + x + y^2 < x < 0.
    \end{align*}
    This gives us the desired contradiction.
    Thus the right-hand side of \eqref{eq:mu_expansion} is invertible, and hence so is the left-hand side, with inverse given by
    \begin{align}\label{eq:mu_expansion_inverse}
        \left( I + \lambda A^2(I + A)^{-1} \right)^{-1} 
        = 
        (I + A) (I + \mu_2 A)^{-1} (I + \mu_1 A)^{-1}.
    \end{align}
    To conclude the proof we need to show that the right-hand side of this expression is uniformly bounded.
    For that we deduce bounds for $\mu_1$ and $\mu_2$.
    Since $\mu_1 \mu_2 = \lambda$ we can assume with out loss of generality that $|\mu_1| \leq \sqrt{|\lambda|} \leq |\mu_2|$.
    Then from $\mu_1 + \mu_2 = 1 $ we find that $|\mu_2| \geq \frac{1}{2}$.
    With this estimate and $w = \mu_2^{-1}$ we estimate the right-hand side of \eqref{eq:mu_expansion_inverse}:
    \begin{align*}
       & \norm{(I + A) (I + \mu_2 A)^{-1} (I + \mu_1 A)^{-1}}
        =
            \norm{(I + \mu_2 w A) (I + \mu_2 A)^{-1} (I + \mu_1 A)^{-1}}\\
        & \qquad =
            \norm{\left( w (I + \mu_2 A) + (1 - w) I \right) (I + \mu_2 A)^{-1} (I + \mu_1 A)^{-1}}\\
        & \qquad =
            \norm{w (I + \mu_1 A)^{-1} + (1-w) (I + \mu_2 A)^{-1} (I + \mu_1 A)^{-1}}\\
        & \qquad \leq
           |w| \MA + |1-w| \MA^2
        \leq
            \MA (2 + \MA),
    \end{align*}
    since $|w| \leq 2$ and $|1-w| = |1-\mu_2^{-1}| = |\mu_1/ \mu_2| \leq 1$. 
    For $\lambda = 0$ the estimate is immediate since $\MA \ge 1$.
    This concludes the proof.
\endproof
The resolvent estimate \eqref{eq:resolvent_estimate_A_3pi4} implies that the operator $- (A - A_\alpha) $ satisfies for each $ \alpha > 0$ a similar resolvent estimate on a smaller sector, cf.~Corollary \ref{cor:resolvent_esti-error} below. We start with a preparatory lemma.
\begin{lemma}\label{lem:alpha}
Let $B: \mathcal{D}(B) \subseteq \ix \to \ix$ be a closed and densely defined operator such that for some $\eta \in [0, \pi] $, we have
$ \clSec{\eta} \subseteq\rho(-B) \cup \{0\}$ and $\norm{(I + \lambda B)^{-1}} \leq M$ for all 
    $\lambda \in \clSec{\eta}$. 
    Then it holds $\norm{(I + \lambda (\alpha B))^{-1}} \leq M$
    for all $\lambda \in \clSec{\eta}$ and $\alpha > 0$.
\end{lemma}
\proof
    This easily follows from the cone property of the sector, namely, for $\lambda \in \clSec{\eta}$ we have $\lambda \alpha^{-1} \in \clSec{\eta}$
    for all $\alpha > 0$. 
\endproof
\begin{corollary}\label{cor:resolvent_esti-error}
    For all $\lambda \in \clSec{\pi/2}$
    it holds
    \begin{align}\label{eq:resolvent_est_approx_b}
        \norm{(I + \lambda \alpha A^2(I + \alpha A)^{-1})^{-1}} \leq \MA (2 + \MA). 
    \end{align}
\end{corollary}
\proof
    This is a simple consequence of Theorem~\ref{thm:res_est}. In fact, by Lemma~\ref{lem:alpha} we have that $\alpha A$ fulfills \eqref{eq:resolvent_estimate_A_3pi4},
    and thus by Theorem~\ref{thm:res_est}, the operator $ \alpha^2 A^2(I + \alpha A)^{-1}$ satisfies an estimate of the form \eqref{eq:resolvent_est_approx_b}.
    By another application of Lemma~\ref{lem:alpha} we find that the operator $\alpha^{-1} \left( \alpha^2 A^2(I + \alpha A)^{-1}\right) = \alpha A^2(I + \alpha A)^{-1}$ indeed also satisfies an estimate of the form \eqref{eq:resolvent_est_approx_b}.
\endproof

To show that the semigroup infinitesimally generated by $-(A-A_\alpha)$ is bounded and analytic, we need that the resolvent estimate \eqref{eq:resolvent_est_approx} extends to an open sector slightly larger than the half plane, cf. the following theorem.
The statement is similar to other sectorial resolvent extensions and the proof is postponed to the appendix, cf.~Section \ref{appendix}.
\begin{theorem}\label{thm:sector_extension}
    Let $B: \mathcal{D}(B) \subseteq \ix \to \ix$ be a closed and densely defined operator such that $ \clSec{\pi/2} \subseteq \rho(-B) \cup \{0\} $, and moreover for all $\lambda \in \clSec{\pi/2} $ it holds $\norm{(I + \lambda B)^{-1}} \leq M$.
    Then for all $\varepsilon \in (0, \arcsin(1/M))$ we have $\oSec{\pi/2 + \varepsilon} \subseteq \rho(-B) $, and for all $\lambda \in \oSec{\pi/2 + \varepsilon}$ it holds 
    \begin{align}
    \label{eq:sector_extension}
        \norm{(I + \lambda B)^{-1}} \leq \frac{M}{1 - \sin(\varepsilon) M}.
    \end{align}
\end{theorem}
This theorem can directly be applied to show that the operator $A-A_\alpha$ is sectorial with angle $< \pi/2$ uniformly in $\alpha$.
\begin{corollary}\label{cor:sectorial_approx}
   For all $\varepsilon \in (0, \arcsin(1/(\MA (2 + \MA))))$ we have $\oSec{\pi/2 + \varepsilon} \subseteq \rho(-(A-A_\alpha))$ and for all $\lambda \in \oSec{\pi/2 + \varepsilon}$ 
   it holds 
   \[
    \norm{(I + \lambda \alpha A^2(I + \alpha A)^{-1})^{-1}} \leq \frac{\MA (2 + \MA)}{1 - \sin(\varepsilon)(\MA (2 + \MA))}.
   \]
\end{corollary}
\proof
Since $\alpha A^2(I + \alpha A)^{-1}$ satisfies \eqref{eq:resolvent_est_approx_b}, this follows directly from Theorem~\ref{thm:sector_extension}.
\endproof
A similar resolvent estimate of the operator $ A-A_\para $ is considered in \cite[proof of Theorem 2.1]{huang_zheng_2005}. 
In the present paper, a different proof is provided and an explicit bound is exploited.
From the corollary it follows that $-(A-A_\alpha)$ is indeed the infinitesimal generator of an analytic semigroup $ E_\alpha(t), \, t \ge 0 $.

Next we provide an upper bound for the right-hand side of \eqref{eq:sector_extension}, which helps us in computing an explicit uniform bound for $E_\para(t)$.
\begin{corollary}\label{cor:sector_extension_bound}
    Let the assumptions of Theorem~\ref{thm:sector_extension} hold. Then for $\varepsilon \in (0, \arcsin(1/(2M))]$
    it holds $\norm{(I + \lambda B)^{-1}} \leq 2M$ for all $\lambda \in \oSec{\pi/2 + \varepsilon}$.
\end{corollary}
\proof
    This follows from the fact that the function 
    $\varepsilon \mapsto M/(1 - \sin(\varepsilon) M)$ is monotonically increasing for $\varepsilon \in (0, \arcsin(1/(2M)))$ and thus the maximum is attained at the end of the interval.
\endproof

Below we show that the semigroup $S(t)$ is bounded and explicitly  compute the bound, where we use the Cauchy integral representation of the semigroup \cite[Def.~4.2]{engel_nagel}. 
    Note that boundedness directly follows from a general generation theorem \cite[Prop.~4.3]{engel_nagel}.
    To explicitly calculate the norm and understand its dependence on $M$, we follow the proof of \cite[Prop.~4.3]{engel_nagel}. The proof of the theorem is presented in the appendix, cf. Section \ref{appendix}.
\begin{theorem} 
\label{th:ealp_bounded}
Let $B$ fulfill the assumptions of Theorem~\ref{thm:sector_extension} and let $S(t)$ be the semigroup generated by $-B$.
Then we have
\begin{align}
\label{eq:ealp_bounded}
\norm{S(t)} \leq M(7 + \ln(1 + 4M)) \ \textup{ for } \ t \ge 0.
\end{align}
\end{theorem}
%
%
From Theorem~\ref{th:ealp_bounded} we immediately obtain the following important result.
%
%
\begin{corollary}
\label{th:ealp_bounded_b} 
    The semigroup $E_\para(t)$ is bounded uniformly in $ \para > 0 $. More precisely,  $\|E_\para(t)\| \leq  \MA (2 + \MA)(7 + \ln(1 + 4\MA (2 + \MA)))$.
\end{corollary}
\proof
By Corollary~\ref{cor:sectorial_approx} we know that $A-A_\para$ is sectorial with angle $< \pi/2$ uniformly in $ \alpha $, and thus by an application of Theorem~\ref{th:ealp_bounded} we find the bound.
\proofend

There is also a more direct way to show $-(A-A_\para)$ is the infinitesimal generator of an analytic semigroup which is bounded uniformly in $ \para > 0 $.
\begin{theorem}
    Let $A$ be sectorial of angle $\theta \in [0, \pi/4)$ with $0 \in \rho(A)$. 
    Then the operator $-(A-A_\para)$ is the infinitesimal generator of an analytic semigroup $E_\para(t)$ which is uniformly bounded in $\para > 0$.
\end{theorem}
\proof
    By \eqref{eq:diff_rep} and the fact that $0 \in \rho(A)$ we have
    \begin{align*}
        -(A- A_\para)^{-1} = -\left( \alpha A^2 (I + \alpha A)^{-1}\right)^{-1} = - \alpha^{-1} (I + \alpha A) A^{-2} = - \alpha^{-1} A^{-2} - A^{-1}.
    \end{align*}
    By \cite[Prop.~2.1.1]{Haase[06]} $A^{-1}$ is also sectorial of angle $\theta$.
    Thus also $A^{-2} = (A^{-1})^2$ is sectorial with angle $2 \theta < \pi/2$ due to the scaling property of sectorial operators \cite[Prop.~3.1.2]{Haase[06]} and the fact that $\theta < \pi/4$. 
    Thus, by Lemma~\ref{lem:alpha} and \cite[Chap.~II, Prop.~4.3 and its proof]{engel_nagel}, both $-\alpha^{-1}A^{-2}$ and $-A^{-1}$ generate bounded analytic semigroups, where the former is uniformly bounded in $\alpha$ on a common sector $\oSec{\delta}$, i.e., with an angle $\delta > 0$ independent of $\alpha$.
    Additionally, these two infinitesimal generators are bounded operators, since $0 \in \rho(A)$, and the generated semigroups thus can be written as $e^{-t \alpha^{-1} A^{-2}}$ and $e^{-t A^{-1}}$, respectively, and they commute, cf.~\cite[Ex.~I.3.17]{engel_nagel}.
    Thus also the product $e^{-t \alpha^{-1} A^{-2}} e^{-t A^{-1}}$ is an analytic semigroup which is uniformly bounded in $ \alpha $  on the common sector $\oSec{\delta}$, with infinitesimal generator $-\alpha^{-1} A^{-2} - A^{-1}$, 
    cf.~\cite[Sec.~II.2.7]{engel_nagel}.
    Thus by the one-to-one correspondence of sectorial operators and generators of analytic semigroups (see, e.g., \cite[Chap.~2, Thm.~5.2 and its proof]{pazy_1983}, \cite[Chap.~II, Thm.~4.6 and its proof]{engel_nagel} or \cite[Prop.~3.4.4 and nearby results]{Haase[06]}), $\alpha^{-1} A^{-2} + A^{-1}$ is sectorial
    with angle $<\pi/2$ uniformly in $ \alpha $ since both this angle and the constants in the resolvent estimate depend only on $\delta$ and the uniform bound of the semigroups on $\oSec{\delta}$, which are independent of $\alpha$. 
    Finally, again by \cite[Prop.~2.1.1]{Haase[06]} the same holds for the inverse $A-A_\para$.
    The uniform boundedness of $E_\para(t)$ now follows from Theorem~\ref{th:ealp_bounded}.
   \proofend

In order to apply the bound (\ref{eq:ealp_bounded}) to estimate the first misfit term in \eqref{eq:error-decomp}, we need to show that the semigroup $E_\para$ is identical to the product semigroup $e^{tA_\para} \E(t)$, cf. the following theorem. For the Hilbert space case,
a concise and different proof may be found in \cite[Lem.~1]{showalter1974}.
%
\begin{theorem}
\label{th:epararep}
   For fixed $ \para > 0 $, the family of operators $e^{tA_\para} \E(t)$, $t \ge 0$, is a $C_0$-semigroup and identical to $E_\para(t)$.
\end{theorem}
\proof
    To show that the considered product of two $C_0$-semigroups is again a $C_0$-semigroup, we need to show that the semigroups commute.
    In order to do this, we use the Yosida approximation of $-A$ given by $ -\A_n $, where $\A_n = n A R(n, -A)$.
    We then have that $\A_n$ and $A_\para$ commute on $\ix$:
    \begin{align*}
        \A_n A_\para x &=  n A R(n, -A) A (I + \para A)^{-1} x =  n A^2 R(n, -A) (I + \para A)^{-1} x\\
        &= n A^2 (I + \para A)^{-1} R(n, -A) x = n A (I + \para A)^{-1} A R(n, -A) x = A_\para \A_n x,
    \end{align*}
    since $-A$ commutes with its resolvent operator $R(\lambda, -A)$ and the resolvents $R(\lambda_1, -A)$ and $R(\lambda_2, -A)$ commute.
    Thus the exponentials $e^{-t\A_n}$ and $e^{tA_\para}$ commute, cf.~\cite[Ex.~I.3.17 (3)]{engel_nagel}. A limit procedure then shows that the semigroups $e^{tA_\para}$ and $\E(t)$ commute:
    \begin{align*}
        \E(t) e^{tA_\para} x 
        = 
            \lim_{n \to \infty} e^{-t\A_n} e^{tA_\para} x
        =
            \lim_{n \to \infty} e^{tA_\para} e^{-t\A_n} x
        =
            e^{tA_\para} e^{-tA} x = e^{tA_\para} \E(t) x,
    \end{align*}
    where we used the convergence of the Yosida approximation \cite[Chap.~I, Thm.~5.5]{pazy_1983}.
    Thus the product $e^{tA_\para} \E(t)$ is again a $C_0$-semigroup \cite[Sec.~I.5.15]{engel_nagel}.
    It moreover follows that the two semigroups $e^{tA_\para} \E(t)$ and $E_\para(t)$ coincide, 
    see \cite[Thm.~1]{Trotter[59]}. For completeness we provide a short proof of this by showing that they have the same infinitesimal generator, 
    which is sufficient since a $C_0$-semigroup is uniquely determined by its infinitesimal generator \cite[Thm.~II.1.4]{engel_nagel}.
    For $x \in \ix $ and $t > 0$ we have
    \[
        \frac{e^{tA_\para} \E(t) x - x}{t} = \frac{e^{tA_\para} \E(t) x - \E(t)x}{t} + \frac{\E(t) x - x}{t}
        =
        \E(t) \frac{e^{tA_\para} x - x}{t} + \frac{\E(t) x - x}{t},
    \]
    where we used the commutativity of the semigroups. The first term on the right-hand side converges to $ A_\para x $ as $ t \to 0 $. Thus the left-hand side converges if and only if the second term on the right-hand side converges as $ t \to 0 $, with respective limits $ B $ and $ -A $ on the domain $ \mathcal{D}(A) $, 
    where $B$ denotes the infinitesimal generator of $e^{tA_\para} \E(t)$. This completes the proof of the theorem. 
    %
\proofend

\noindent
\section{Further estimates of the approximation error (\ref{eq:error-decomp})}
\label{approx_error}

We are now in position to proceed with the main error estimate (\ref{eq:error-decomp}) which in view of Theorem \ref{th:epararep} can be written as
\begin{align}
\norm{\ust - \upardel} \le
\norm{(I -E_\para(\tst))\ust} + \norm{\Rpara} \delta
\for \para > 0.
\label{eq:error-decomp-b}
\end{align}
We start with estimates for the misfit term from (\ref{eq:error-decomp-b}).
\begin{proposition}
\label{th:semigroup_diffalp}
\begin{enumerate}[label=(\alph*)]
\item For each $ t \ge 0 $ and any $ \ust \in \mathcal{X} $, there holds
\begin{align}
\label{eq:semigroup_diffalp_a}
\norm{\Sparakla\ust} \to 0 \ \textup{ as } \ \alpha \to 0.
\end{align}
\item For each $ t \ge 0 $ and each $ p \in \{1,2\} $,  we have
\begin{align}
\label{eq:semigroup_diffalp_b}
\norm{\Sparakla\ust} \le c_p t^{p/2} \norm{A^p \ust} \para^{p/2} \ \textup{ for }
\ust \in \mathcal{D}(A^p), \ \alpha > 0,
\end{align}
where $ c_p > 0 $ denotes some finite constant that is independent of $t$.
\end{enumerate}
\end{proposition}
\proof
For notational convenience, let $ D_\alpha = -(A - A_\para) $ for $ \para > 0 $. We have
\begin{align}
E_\para(t)u -u = \int_0^t  E_\para(s) D_\alpha u \, ds
\quad \text{for } u \in \mathcal{D}(A), \ \para > 0,
\label{eq:semigroup_diffalp_c}
\end{align}
which in fact is a well-known identity for semigroups of operators,
cf.~e.g.,
\cite[Chap.~II, Lem.~1.3]{engel_nagel},
\cite[Thm.~2.2.7]{Sinha_Srivastava[17]},
or \cite[Chap.~1, Eq.~(3.15)]{pazy_1983}.
From (\ref{eq:semigroup_diffalp_c}) and the boundedness
of $ E_\alpha(t) $,
cf.~Corollary \ref{th:ealp_bounded_b},
we then immediately obtain
\begin{align}
\label{eq:semigroup_diffalp_d}
\norm{\Sparakla u} \le M_2 t \norm{ D_\alpha u  } \quad \text{for }
u \in \mathcal{D}(A), \ \alpha > 0,
\end{align}
where $ M_2 $ denotes some constant. Estimate (\ref{eq:semigroup_diffalp_d}) provides the basic ingredient for further estimates.
In fact, since $ D_\alpha u \to 0 $ as $ \alpha \to 0 $ for each $ u \in \mathcal{D}(A) $, the estimate (\ref{eq:semigroup_diffalp_d}) then
immediately implies $ E_\para(t) \to I $ strongly on $ \mathcal{D}(A) $ as
$ \alpha \to 0 $. From the uniform boundedness presented in Corollary \ref{th:ealp_bounded_b} we then obtain (\ref{eq:semigroup_diffalp_a}), which is the first assertion of the proposition.

We now consider statement (b) of the proposition for the case $ p = 2 $. This follows easily from both our basic estimate (\ref{eq:semigroup_diffalp_d})
and the elementary estimate
$ \norm{D_\para u} \le \MA \norm{A^2u} \para$ for $ u \in \mathcal{D}(A^2), \ \alpha > 0 $, cf.~(\ref{eq:diff_rep}).

In what follows, we verify the other statement in part (b) of the proposition, this is the intermediate smoothness case $ p = 1 $. This will be done by applying part (b) for $  p = 2 $ to regularized elements of $ \mathcal{D}(A) $. For this purpose, for given $ u \in \mathcal{D}(A) $, we introduce regularizers
$$ v_\beta = (I + \beta A)^{-1} u, \quad \beta > 0. $$
We then have $ v_\beta \in \mathcal{D}(A^2) $ and
\begin{align*}
\norm{ u - v_\beta } \le \MA \norm{Au} \beta, \quad
\norm{ A^2 v_\beta } \le (\MA+1) \norm{Au} \beta^{-1}
\qquad (\beta > 0),
\end{align*}
which follows from simple computations that are left to the reader.
We now apply statement (b) for $ p = 2 $ and $ u = v_\beta $ with $ \beta = (t\alpha )^{1/2} $. This yields
\begin{align*}
\norm{ (E_\alpha(t) - I)u } & \le
\norm{ (E_\alpha(t) - I)v_\beta } + \norm{ (E_\alpha(t) - I)(u-v_\beta) }
\\
& \le c_2 t \norm{ A^2 v_\beta } \alpha + (\Mres+1) \norm{u - v_\beta}
\\
& \le \big( c_2 (\MA+1) + (\Mres+1)\MA \big) \norm{ A u } (t\alpha)^{1/2}.
\end{align*}
This completes the proof of the proposition.
\proofend
\begin{remark}
\begin{enumerate}[label=(\arabic*)]
\item
The convergence statement (a) is also considered in \cite[proof of Thm.~3.2]{huang_zheng_2005}, and in fact it also follows from approximation theorems for semigroups by utilizing Theorem~\ref{th:ealp_bounded} above,
cf.~e.g., \cite[Chap.~3, Thm.~4.5]{pazy_1983} or
\cite[Chap.~1, Thm.~7.2]{Goldstein[85]}.
The case $ p = 2 $ in part~(b) of Proposition \ref{th:semigroup_diffalp} extends \cite[Thm.~1]{showalter1974} to Banach spaces.
The intermediate case $ p = 1 $ can be proven alternatively by utilizing an interpolation inequality. Finally, the statement in (b) can be extended to any real $ 0 < p < 2 $ by utilizing fractional powers of operators.

\item
The convergence statement (a) implies uniqueness of the searched-for initial state $ u_0  = u(0) $. More generally, it turns out that any analytic semigroup is injective for each  $ t > 0 $, cf. \cite[Lem.~3.1]{delaubenfels[91]}.
\end{enumerate}
\end{remark}

\noindent
The following result provides the main ingredient for the estimation of the noise amplification term in (\ref{eq:error-decomp-b}).
\begin{proposition}
\label{th:semigroup_aalp}
There holds
\begin{align}
\label{eq:semigroup_aalp}
\norm{e^{t A_\alpha}} \le \cc e^{t/\alpha} \ \textup{ for } \ t \ge 0, \ \alpha > 0,
\end{align}
for some finite constant $\cc \ge 1 $.
\end{proposition}
\proof
According to (\ref{eq:yosida_rep}) and
\cite[Chap.~I, Ex.~3.17]{engel_nagel}, the semigroup generated by $ A_\alpha $ can be written as
$$ e^{t A_\alpha} = e^{t/\alpha} e^{-(t/\alpha) (I + \alpha A)^{-1}}, \quad t \ge 0
\quad (\alpha > 0).
$$
%
By assumption,  $A$ satisfies \eqref{eq:resolvent_estimate_A_3pi4}, and thus  we have
$  \norm{(I + \lambda A)^{-1}} \le \MA $ for any $ \lambda \in \mathbb{C}, \, \mathbf{Re} \  \lambda \ge 0 $.
Elementary computations then show that a similar estimate holds
if the operator $ A $ is replaced by $ I + \alpha A $, i.e.,
$$ \norm{(I + \lambda (I + \alpha A))^{-1}} \le \MA \ \text{ for }
\lambda \in \mathbb{C}, \ \mathbf{Re} \ \lambda \ge 0 \quad (\alpha > 0), $$
for the same constant $ \MA $ as above.
A similar estimate then holds for the inverse operator of
$ I + \alpha A $, with the upper bound $ \MA $ replaced by $ \MA + 1 $,
%
$$ \norm{(I + \lambda (I + \alpha A)^{-1})^{-1}} \le \MA + 1 \ \text{ for }
\lambda \in \mathbb{C}, \ \mathbf{Re} \ \lambda \ge 0 \quad (\alpha > 0),
$$
%
cf.~\cite[Prop.~2.1.1 b)]{Haase[06]}.
Therefore, the operators $ -(I + \alpha A)^{-1}, \, \alpha > 0 $, are infinitesimal generators of holomorphic semigroups, respectively, that are uniformly bounded in $ \alpha > 0 $, i.e.,
%
$$ \sup_{s \ge 0} \norm{e^{-s (I + \alpha A)^{-1}}} \le
\cc \quad (\alpha > 0),  $$
for some finite constant $ \cc \ge 1 $ that may be chosen independently of $ \alpha > 0   $, cf., e.g.,
\cite[Prop.~2.1.1 a)]{Haase[06]} and
\cite[Prop.~II.4.3 and its proof]{engel_nagel}.
\proofend
\begin{remark}
\begin{enumerate}[label=(\alph*)]
\item
A rough bound for the system of semigroups $ e^{t A_\alpha}, \, t \ge 0 \ (\alpha > 0) $
can be obtained more easily.
In fact, from
the representation (\ref{eq:yosida_rep}) we immediately obtain
$ \norm{A_\alpha} \le \frac{\MA+1}{\alpha} $ and thus
$ \norm{e^{t A_\alpha}} \le e^{t(\MA+1)/\alpha} \ \textup{ for } \ t \ge 0, \ \alpha > 0 $.

\item Under stronger conditions, estimate (\ref{eq:semigroup_aalp}) can be sharpened.
More precisely, if the operator $ -A $ is infinitesimal generator of a uniformly bounded holomorphic semigroup $ \E(z), \, z \in \mathbb{C}, \, \mathbf{Re} \, z \ge 0 $,
then we have
$ \norm{e^{t A_\alpha}} \le 4\cc_1 e^{t/\alpha} \ \textup{ for } \ t \ge 0, \ \alpha > 0 $,
where $ \cc_1 = \sup \{ \Vert \E(z) \Vert :  z \in \mathbb{C}, \, \mathbf{Re} \, z \ge 0 \} $.
This is, the constant factor in (\ref{eq:semigroup_aalp})
may be chosen as $ \cc = 4\cc_1 $.
For more details, we refer to \cite{Duc_Hao_Shishlenin[24]}.
\end{enumerate}
\end{remark}
\section{Parameter choice strategy}
\label{parameterchoice}
In the following, we proceed to utilize the notation from Section \ref{general_setting}. By Proposition \ref{th:semigroup_aalp}
from the previous section, the main error estimate (\ref{eq:error-decomp-b}) can be further estimated as
\begin{align}
\norm{\ust - \upardel} \le
\norm{(I-E_\para(t_0))\ust} + \cc e^{t_0/\para} \delta
\for \para > 0.
\label{eq:error-decomp-c}
\end{align}
In addition, Proposition \ref{th:semigroup_diffalp} allows estimates for the misfit term on the right-hand side of 
(\ref{eq:error-decomp-c}), and then for each smoothness case considered in
that proposition,
we need to balance both terms. For this purpose, below we consider
a~priori parameter choices of the following form,
\begin{align}
\label{eq:pardel}
\pardel = \tst \Big[\mylog \big(\tfrac{a}{\delta (\mylog \frac{1}{\delta})^{\mynu}} \big)\Big]^{-1}, \quad 0 < \delta  \le \delta_0,
\end{align}
where $ a > 0 $ and $ \mynu > 0 $. In addition, $ 0 < \delta_0 < 1 $ denotes some sufficiently small bound.
Similar a~priori parameter choice strategies are considered for solutions of linear ill-posed problems that have a logarithmic source representation, see, e.g., 
\cite{Tautenhahn[98],Hohage[00],Plato[26]}. 
%

We are now in a position to present the main result of this paper.
%

%
\begin{theorem}
\label{th:apriori}
Let the operator $A$ be sectorial of angle $\theta \in [0, \pi/4)$.
\begin{enumerate}[label=(\alph*)]
\item
For each $ \ust \in \ix $ there holds
$ \norm{\udel -\ust} \to 0 $ as $ \delta \to 0 $,
where the parameter choice $ \pardel $ is given by \refeq{pardel}.

\item Let $ \ust \in \mathcal{D}(A^p) $ for $ p \in \{1,2\} $. Then the parameter choice  strategy \refeq{pardel} with
$ \nu = \frac{p}{2} $ yields
\begin{align}
\label{eq:apriori-esti}
\norm{\udel -\ust} \le c
(\mylog{\tfrac{1}{\delta}})^{-p/2},
\quad 0 < \delta \le \delta_0,
\end{align}
where
$ c > 0 $
denotes some finite constant that depends on $ \ust $ but is independent of $ \delta $.
\end{enumerate}
\end{theorem}
\proof
We proceed with the basic error estimate (\ref{eq:error-decomp}).
From Proposition \ref{th:semigroup_aalp} we obtain
%
\begin{align*}
\norm{\ust - \upardel}
& \le
\norm{\Sparakla\ust} + \cc\delta e^{\tst/\para}
\for \para > 0.
\end{align*}
For $ \para = \pardel $, cf.~\refeq{pardel}, we thus obtain
\begin{align}
\label{eq:regerror_basis_esti}
\norm{\ust - \upardeldel}
\le
\norm{\Spardelkla\ust} +
\cc a \big(\mylog \tfrac{1}{\delta}\big)^{-\mynu}.
\end{align}
Part (a) of the theorem now immediately follows from
(\ref{eq:regerror_basis_esti}) and the convergence statement
\refeq{semigroup_diffalp_a} by noting that $ \pardel \to 0 $ as $ \delta \to 0 $. In addition, part (b) of the theorem follows from
(\ref{eq:regerror_basis_esti}) and estimate
\refeq{semigroup_diffalp_b} by noting that $ \pardel \sim
\tst (\mylog \tfrac{1}{\delta} )^{-1} $
as $ \delta \to 0 $.
\proofend

\section{Application: the backward heat equation in $L^p(\Omega)$}
\label{application}

It is well-known that the Dirichlet Laplacian $\Delta: W^{2,p}(\Omega) \cap W^{1,p}_0(\Omega) \subseteq L^p(\Omega) \to L^p(\Omega)$ on bounded, smooth domains $\Omega \subseteq \mathbb{R}^d$ for $d \in \mathbb{N}$ and even more general elliptic operators generate bounded, analytic semigroups  for $p \in (1, \infty)$ \cite[Thm.~7.3.6]{pazy_1983}.
To apply the above theory we need to guarantee that the operator $-\Delta$ is sectorial of angle smaller than $\pi/4$.
Following the numerical range argument in the proof of \cite[Thm.~7.3.6]{pazy_1983}, this can be verified for a restricted range of $p$.
We will recall the proof here for the simple Laplacian highlighting the dependence of the angle on the parameter $p$.
It extends to more general elliptic operators, where the admissible range of $p$ depends on the coefficients of the operator.

\begin{figure}[H]
        \centering
        \begin{tikzpicture}[scale=1.65, >=stealth]
            \def\angnu{66}       
            \def\angnuone{59}    
            \def\angnuw{40}      
            \def\R{2.15}      

            \definecolor{sigmaCol}{RGB}{210,230,255}
            \definecolor{sCol}{RGB}{255,221,204}
            \definecolor{wCol}{RGB}{206,238,206}

            \fill[sigmaCol] (0,0) -- ({-(180-\angnu)}:\R)
                arc[start angle={-(180-\angnu)}, end angle={180-\angnu}, radius=\R] -- cycle;

            \fill[sCol] (0,0) -- ({180-\angnuone}:\R)
                arc[start angle={180-\angnuone}, end angle={180+\angnuone}, radius=\R] -- cycle;

            \fill[wCol] (0,0) -- ({180-\angnuw}:\R)
                arc[start angle={180-\angnuw}, end angle={180+\angnuw}, radius=\R] -- cycle;

            \draw[->, thick] (-2.25,0) -- (2.45,0) node[right] {$\RP$};
            \draw[->, thick] (0,-2.00) -- (0,2.20) node[above] {$\IP$};

            \draw[thick] ({180-\angnu}:0) -- ({180-\angnu}:\R);
            \draw[thick] ({-(180-\angnu)}:0) -- ({-(180-\angnu)}:\R);
            \draw[thick] ({180-\angnuone}:0) -- ({180-\angnuone}:\R);
            \draw[thick] ({180+\angnuone}:0) -- ({180+\angnuone}:\R);
            \draw[thick] ({180-\angnuw}:0) -- ({180-\angnuw}:\R);
            \draw[thick] ({180+\angnuw}:0) -- ({180+\angnuw}:\R);

            \draw[thick] (0.35,0) arc[start angle=0, end angle={180-\angnu}, radius=0.35];
            \draw[thick] (0.80,0) arc[start angle=0, end angle={180-\angnuone}, radius=0.80];
            \node at ({0.70*cos((180-\angnu)/2)-0.01},{0.70*sin((180-\angnu)/2)-0.15}) {$\scriptstyle \pi-\nu$};
            \node at ({0.97*cos((180-\angnuone)/2)-0.02},{0.97*sin((180-\angnuone)/2)+0.04}) {$\scriptstyle \pi-\nu_1$};

            \node at (-1.10,-0.08) {$W(\Delta)$};
            \node at (-1.30,1.4) {$S$};
            \node at (1.25,-0.30) {$\Sigma_{\pi-\nu}$};
        \end{tikzpicture}
        \caption{The distance between $ \oSec{\pi - \nu}$ and the numerical range $W(\Delta)$.}
        \label{fig:distance}
    \end{figure}
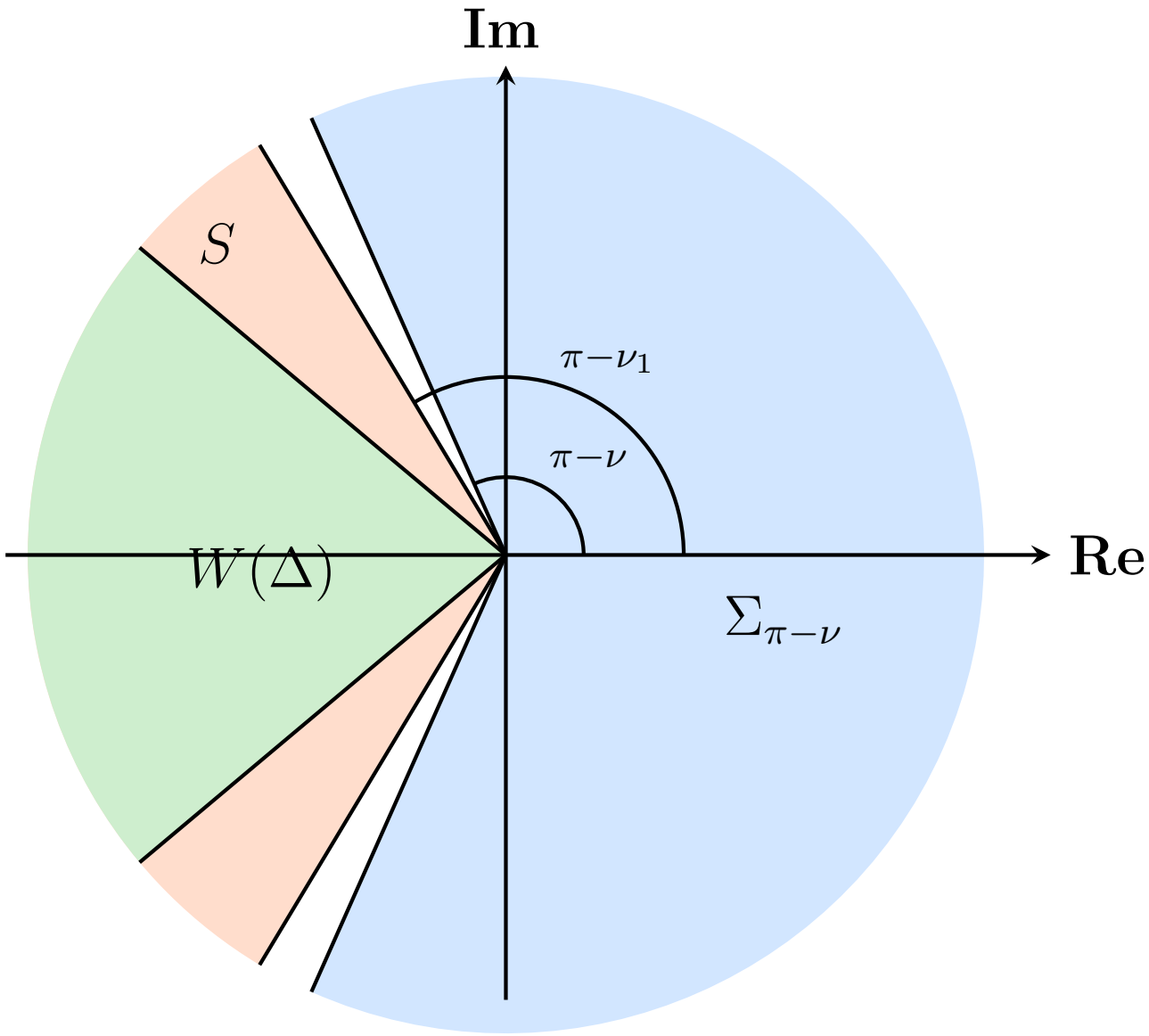

\begin{theorem}
    Let $p \in (4-2 \sqrt{2}, 4 + 2 \sqrt{2})$ and $\Omega \subseteq \mathbb{R}^d, d \in \mathbb{N}$ be a bounded $C^2$ domain. 
    Then the Laplacian $\Delta: \mathcal{D}(\Delta) = W^{2,p}(\Omega) \cap W^{1,p}_0(\Omega) \subseteq L^p(\Omega) \to L^p(\Omega)$ 
    generates a bounded, analytic semigroup, and $-\Delta$ is sectorial of some angle $\theta \in [0, \pi/4)$ in the sense of Section~\ref{general_setting}.
\end{theorem}
\begin{remark}
    The angle $\theta$ is determined by the parameter $p$. From the proof we find that $-\Delta$ is sectorial of angle $\arctan(|p-2|/(2\sqrt{p-1}))$.
\end{remark}
\proof
    We follow the proof of \cite[Thm.~7.3.6]{pazy_1983} and only show the dependence of the angle on the parameter $p$.
    By \cite[Thm.~9.15, Lem.~9.17]{gilbarg_trudinger}, for every $\lambda > 0$ the operator $\lambda I - \Delta: \mathcal{D}(\Delta) \to L^p(\Omega)$ is bijective and thus $(0,\infty) \subseteq \rho(\Delta)$ for $p \in (1,\infty)$.
    We begin by showing that the numerical range of $\Delta$
    \[
        W(\Delta) = \{ (\Delta u, u^*) \, | \, u \in \mathcal{D}(\Delta), \norm{u} = 1, u^* \in L^{p'}(\Omega), \norm{u^*} = 1, (u, u^*) = 1 \}
    \]
    is contained in the closed set $S = \{0\} \cup \{ \lambda \in \mathbb{C} \setminus \{0\} : |\arg \lambda| \geq \pi - \nu_1 \}$,
    where $(\cdot,\cdot)$ denotes the dual pairing in $L^p(\Omega)$ and $\nu_1 = \arctan(|p-2|/(2\sqrt{p-1}))$. 
    Then, since $(0,\infty) \subseteq \rho(\Delta)$, \cite[Thm.~1.3.9]{pazy_1983} yields $\oSec{\pi - \nu} \subseteq \rho(\Delta)$ for all $\nu \in (\nu_1, \pi/2)$ and
    \begin{align}\label{eq:resolvent_bound}
        \norm{(\lambda I - \Delta)^{-1}}_{\mathcal{L}(L^p(\Omega))} \leq \frac{1}{\mathrm{dist}(\lambda, \overline{W(\Delta)})} \quad \text{ for all } \lambda \in \oSec{\pi - \nu}.
    \end{align}
    To estimate the angle of elements in the numerical range we take $u \in \mathcal{D}(\Delta)$ with $\norm{u} = 1$. Then $u^* = |u|^{p-2} \; \overline{u} \in L^{p'}(\Omega)$ and $(u, u^*) = 1$, where $p' = p/(p-1)$ is the conjugate exponent of $p$.
    In fact $u^*$ is even the only element in $L^{p'}(\Omega)$ with $\norm{u^*} = 1$ and $(u, u^*) = 1$, since $L^{p'}$ is strictly convex for $p' \in (1, \infty)$ and then the duality map is single-valued \cite[Ex.~1.1]{brezis}.
    Thus every element $z$ in the numerical range can be written as $z = (\Delta u, u^*)$, where $u \in \mathcal{D}(\Delta)$ with $\norm{u} = 1$:
    \begin{align}\label{eq:numerical_range}
    \begin{split}
        (\Delta u, u^*) &= -\int_\Omega \nabla u \cdot \nabla u^* \diff x
        = -\int_\Omega |u|^{p-2} |\nabla u|^2 + \frac{1}{2} (p-2) |u|^{p-4} \overline{u} \nabla u \cdot (u \nabla \overline{u} + \overline{u} \nabla u) \diff x\\
        &= -\int_\Omega
        \frac{1}{2} p |u|^{p-2} |\nabla u|^2 + \frac{1}{2} (p-2) |u|^{p-4} \overline{u} \; \overline{u} \nabla u \cdot \nabla u \diff x
    \end{split}
    \end{align}
    where we used 
    \[
        \nabla |u|^{p-2} = \nabla (u \overline{u})^{(p-2)/2} = \frac{1}{2} (p-2) (u \overline{u})^{(p-4)/2} (\overline{u} \nabla u + u \nabla \overline{u}) = \frac{1}{2} (p-2) |u|^{p-4} (\overline{u} \nabla u + u \nabla \overline{u}).
    \]
    For $p < 4$ the powers $|u|^{p-4}$ and $|u|^{(p-4)/2}$ are not defined on the set $\{u = 0\}$.
    Here and in the following we set all integrands to $0$ on this set.
    For $p > 2$ these integrands extend continuously by $0$ to $\{u = 0\}$.
    For $p \leq 2$ setting them to $0$ on $\{u = 0\}$ is justified since $\nabla u = 0$ almost everywhere on this set \cite[Lem.~7.7]{gilbarg_trudinger}.
    Moreover, for $p \in (1,2)$ the function $u^*$ need not belong to $W^{1,p'}_0(\Omega)$, so the integration by parts in \eqref{eq:numerical_range} requires justification.
    It remains valid by an approximation argument \cite[Thm.~3.1]{metafune_spina}.
    In order to calculate the angle we would like to compare the imaginary and the real part. To do this we define $|u|^{(p-4)/2} \overline{u} \nabla u =: v + i w$ for some real vector valued functions $v$ and $w$.
    With this definition we can rewrite \eqref{eq:numerical_range} as
    \begin{align*}
    (\Delta u, u^*) &= -\int_\Omega \frac{1}{2} p (v + i w) \cdot (v - i w) + \frac{1}{2} (p-2) (v + i w)^2 \diff x\\
    &=
    -\int_\Omega
        (p-1) |v|^2 + |w|^2 + i (p-2) v \cdot w \diff x
    \end{align*}
    such that
    \[
        \RP(\Delta u, u^*) = -\int_\Omega (p-1) |v|^2 + |w|^2 \diff x = -\sqrt{p-1} \int_\Omega \sqrt{p-1} \;|v|^2 + 1/\sqrt{p-1} \; |w|^2 \diff x < 0.
    \]
    The inequality is strict, since otherwise $v = w = 0$, i.e.\ $\nabla u = 0$ almost everywhere, which implies $u = 0$ as $u \in W^{1,p}_0(\Omega)$, contradicting $\norm{u} = 1$.
    Moreover, we have
    \begin{align*}
        |\IP(\Delta u, u^*)| &\leq |p-2| \int_\Omega |v \cdot w| \diff x \leq |p-2| \int_\Omega \frac{\sqrt{p-1}}{2} |v|^2 + \frac{1}{2\sqrt{p-1}} |w|^2 \diff x\\
        &= \frac{|p-2|}{2\sqrt{p-1}} |\RP((\Delta u, u^*))|,
    \end{align*}
    where we used Young's inequality $a b \leq \varepsilon a^2 + \frac{1}{4\varepsilon} b^2$ with $\varepsilon = \sqrt{p-1}/2$.
    Together this gives 
    \[
    \frac{|\IP(\Delta u, u^*)|}{|\RP(\Delta u, u^*)|} \leq \frac{|p-2|}{2\sqrt{p-1}}
    \]
    from which, together with $\RP(\Delta u, u^*) < 0$, we can deduce from the definition of the tangent function that the numerical range is contained in the set $S$.
    Since the numerical range is contained in the set $S$ and $\nu > \nu_1$ we find a constant $C_\nu > 0$ depending on $\nu$ such that
    \[ 
        \mathrm{dist}(\lambda, \overline{W(\Delta)}) \geq C_\nu |\lambda|.
    \]
    This is intuitively clear from Figure~\ref{fig:distance}.
    More precisely, for $\lambda \in \oSec{\pi - \nu}$ with $\lambda = |\lambda| e^{i \varphi}$ this follows from the fact that the closest point 
    in a closed convex set to point outside of the set lies on the boundary of the set and $S$ is indeed convex since $\pi - \nu_1 > \pi/2$:
    \begin{align*}
        \mathrm{dist}(\lambda, \overline{W(\Delta)}) &\geq
        \mathrm{dist}(\lambda, \overline{S})
        =  |\lambda| \mathrm{dist}(\lambda/|\lambda|, \overline{S}) 
        = |\lambda| \min_{\pm} \min_{r \geq 0} |e^{i \varphi} - r e^{\pm i (\pi-\nu_1)}|\\
        &= |\lambda| \min_{\pm }\min_{r \geq 0} |e^{i \varphi}| |1 - r e^{\pm i (\pi-\nu_1) - i \varphi}|\\
        &= |\lambda| \min_{\pm} \min_{r \geq 0} \sqrt{\left( 1- 2 r \cos(\pm(\pi-\nu_1) - \varphi) + r^2\right)}\\
        &= \min_{\pm} \begin{cases}
            |\lambda| \sqrt{\left( 1 - \cos^2(\pm(\pi-\nu_1) - \varphi)\right)}\,, & \cos(\pm(\pi-\nu_1) - \varphi) \geq 0,\\
            |\lambda|, & \cos(\pm(\pi-\nu_1) - \varphi) < 0,
        \end{cases}\\
        &= \min_{\pm} \begin{cases}
            |\lambda| \sqrt{\sin^2(\pm(\pi-\nu_1) - \varphi)}\,, & \cos(\pm(\pi-\nu_1) - \varphi) \geq 0,\\
            |\lambda|, & \cos(\pm(\pi-\nu_1) - \varphi) < 0,
        \end{cases}\\
        &\geq |\lambda| \sin(\nu - \nu_1) =: C_\nu |\lambda|,
    \end{align*}
    where the minimum is attained at $r = \cos(\pm(\pi - \nu_1) - \varphi)$ in the first case and at $r = 0$ in the second.
    The last inequality follows from the fact that in the first case the angle $\alpha_\pm := \pm(\pi - \nu_1) - \varphi$, taken modulo $2\pi$ in $(-\pi, \pi]$,
    satisfies $\nu - \nu_1 \leq |\alpha_\pm| \leq \pi/2$, since $|\varphi| < \pi - \nu$ and $\cos \alpha_\pm \geq 0$. This implies $|\sin \alpha_\pm| \geq \sin(\nu - \nu_1)$.
    In the second case $|\lambda| \geq |\lambda| \sin(\nu - \nu_1)$ holds trivially.
    This lower bound together with \eqref{eq:resolvent_bound} gives $\norm{(\lambda I - \Delta)^{-1}} \leq 1/(C_\nu |\lambda|)$ for all $\lambda \in \oSec{\pi - \nu}$ and all $\nu \in (\nu_1, \pi/2)$.
    In particular, $\oSec{\pi - \nu_1} = \bigcup_{\nu \in (\nu_1, \pi/2)} \oSec{\pi - \nu} \subseteq \rho(\Delta) = \rho(-(-\Delta))$.
    By the equivalent formulation \eqref{eq:resolvent_estimate_A}, this shows that $-\Delta$ is sectorial of angle $\nu_1$ in the sense of Section~\ref{general_setting}.
    To guarantee that this angle is smaller than $\pi/4$ we need to restrict the range of $p$.
    Since the tangent function is increasing on $[0, \pi/2)$, we have
    \[
        \nu_1 < \frac{\pi}{4}
        \Leftrightarrow \frac{|p-2|}{2\sqrt{p-1}} < 1
        \Leftrightarrow p^2 - 8p + 8 < 0
        \Leftrightarrow p \in (4 - 2\sqrt{2}, 4 + 2\sqrt{2}),
    \]
    where we squared both sides of $|p-2| < 2\sqrt{p-1}$, which are nonnegative.
    This is the range of $p$ for which the negative Laplacian is sectorial of angle strictly smaller than $\pi/4$.
\proofend

Consequently, the backward heat equation \eqref{eq:backward_heat} is an instance of the abstract problem considered in Section~\ref{general_setting}
with $\ix = L^p(\Omega)$ and $A = -\Delta$, $\mathcal{D}(A) = W^{2,p}(\Omega) \cap W_0^{1,p}(\Omega)$, for every $p \in (4-2\sqrt{2}, 4+2\sqrt{2})$.
In particular, all results of Sections~\ref{general_setting}--\ref{parameterchoice} apply.
By Theorem~\ref{th:apriori}, the quasi-reversibility approximation $\udel$ with the parameter choice \eqref{eq:pardel} converges to the initial state $\ust$ in $L^p(\Omega)$ as $\delta \to 0$.
If $\ust \in \mathcal{D}(A) = W^{2,p}(\Omega) \cap W_0^{1,p}(\Omega)$ or $\ust \in \mathcal{D}(A^2) = \{ u \in \mathcal{D}(A) : \Delta u \in \mathcal{D}(A) \}$, it does so with the logarithmic rate \eqref{eq:apriori-esti}.

\section{Numerical results}
\label{numerics}

\begin{figure}[!htbp]
    \centering
    \begin{subfigure}{0.45\textwidth}
      \centering
      \includegraphics[width=\textwidth]{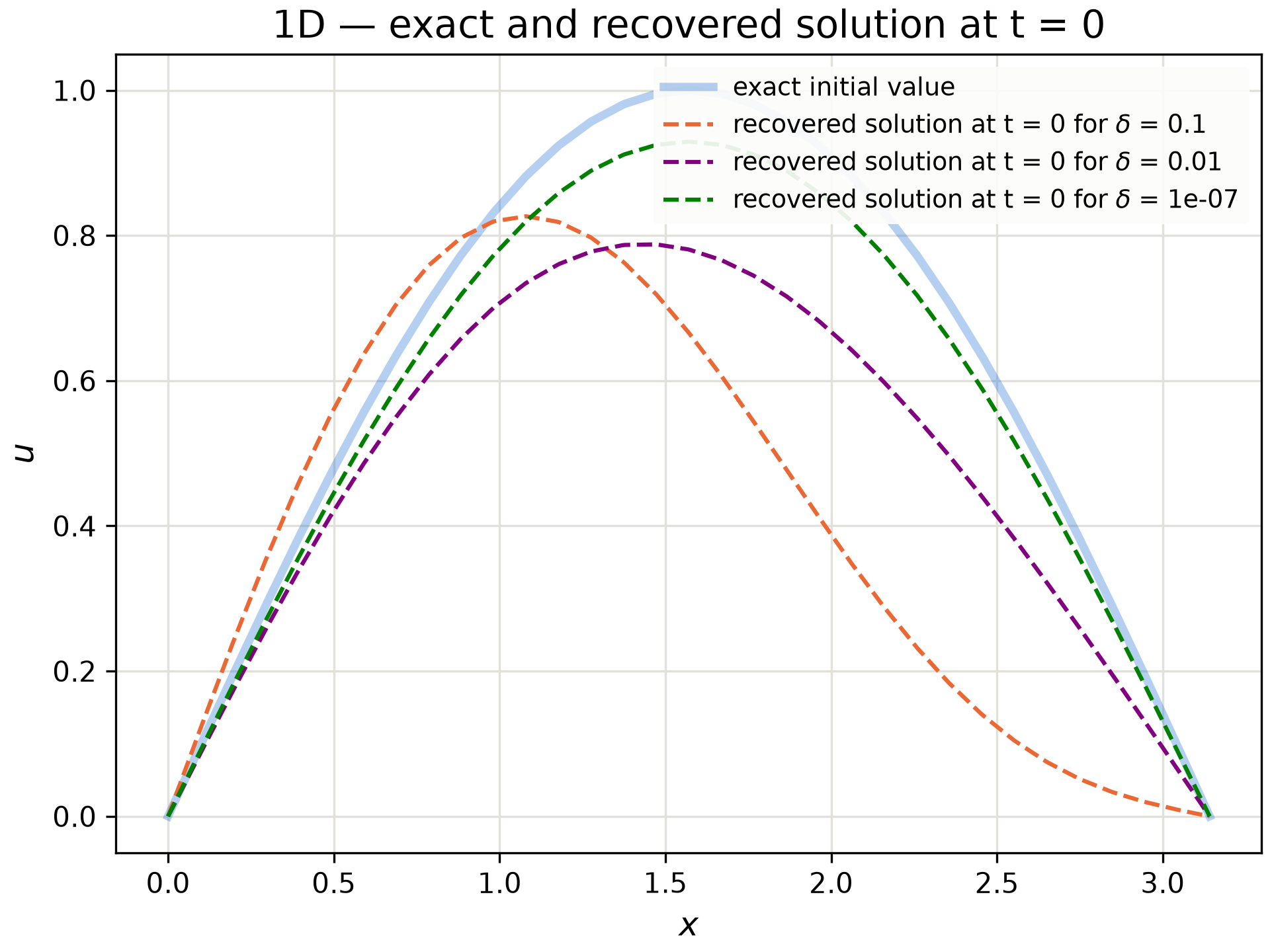}
      \caption{Exact initial state and recoveries for $\delta = 10^{-1}$, $10^{-3}$ and $10^{-15}$.}
      \label{fig:initial}
    \end{subfigure}
    \hfill
    \begin{subfigure}{0.45\textwidth}
      \centering
      \includegraphics[width=\textwidth]{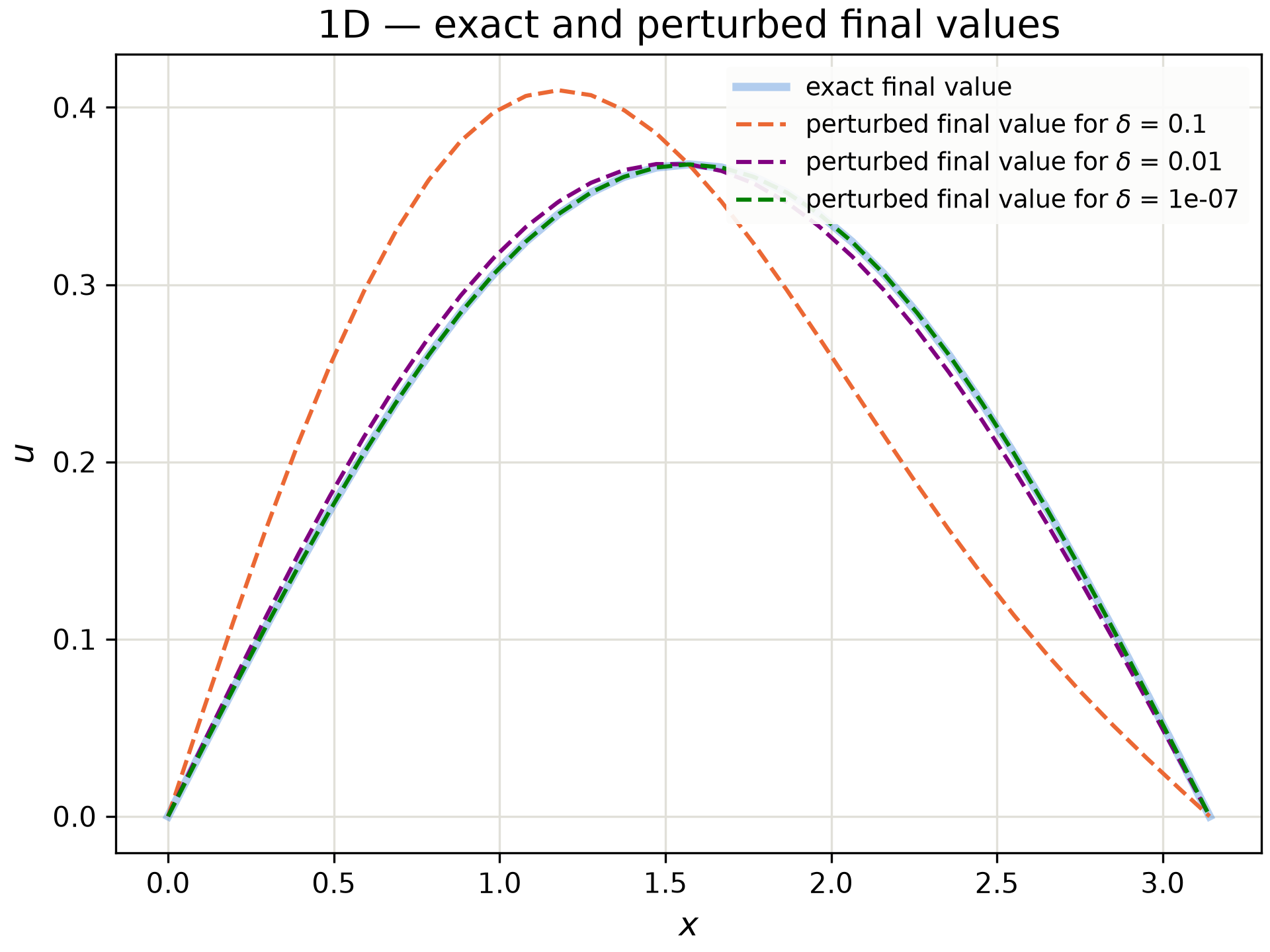}
      \caption{Interpolated terminal state and perturbed data for $\delta = 10^{-1}$, $10^{-2}$ and $10^{-7}$.}
      \label{fig:terminal}
    \end{subfigure}
    \caption{One-dimensional quasi-reversibility experiment on $(0,\pi)$.}
      \label{fig:num_sol_1d}
\end{figure}

\begin{figure}[!htbp]
    \begin{subfigure}{0.5\textwidth}
        \centering
        \includegraphics[width=0.9\linewidth]{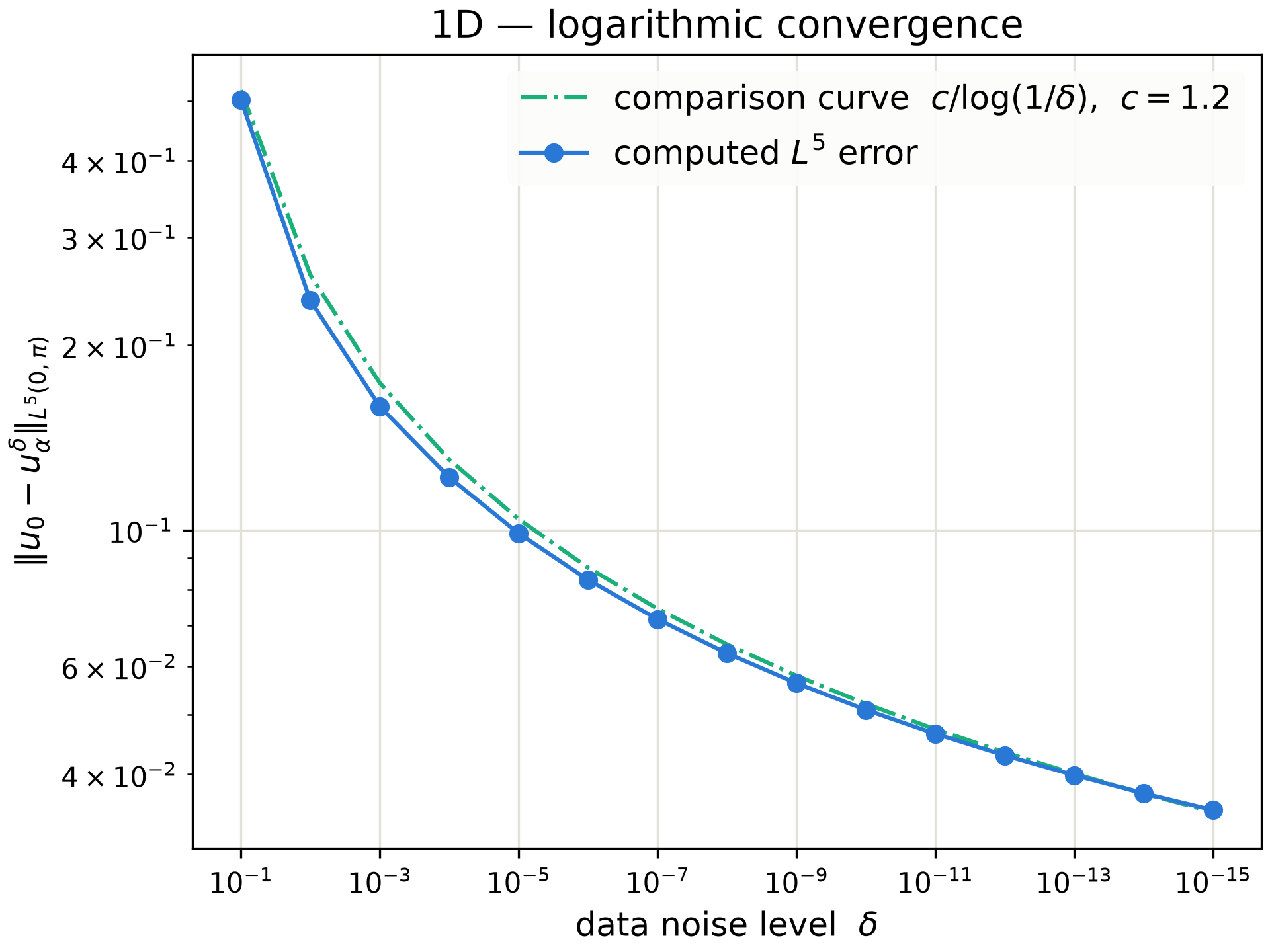}
        \caption{One space dimension, $c = 1.2$.}
    \end{subfigure}
    \hfill
    \begin{subfigure}{0.5\textwidth}
        \centering
        \includegraphics[width=0.9\linewidth]{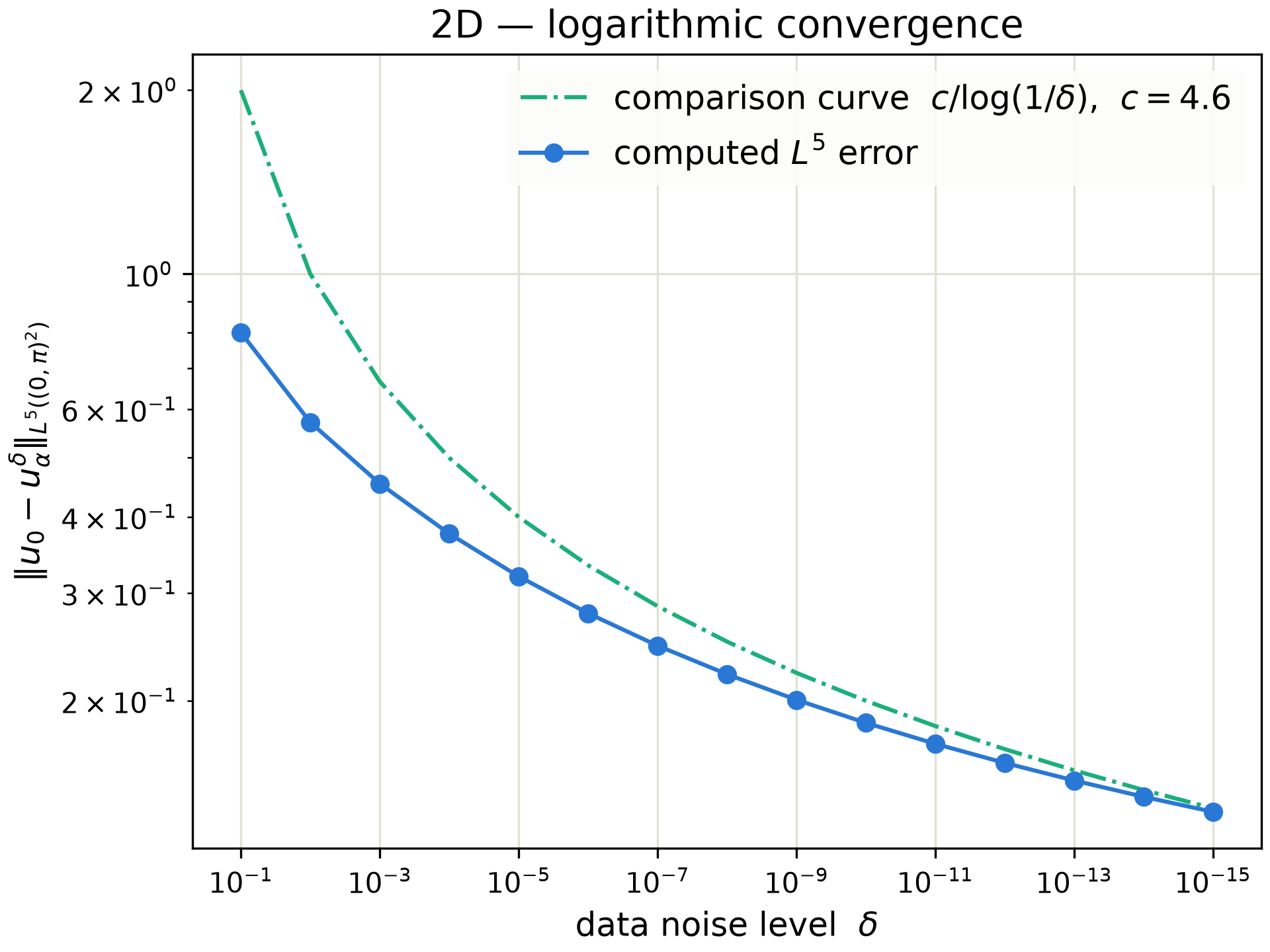}
        \caption{Two space dimensions, $c = 4.6$.}
    \end{subfigure}
    \caption{Computed $L^5$ error and the comparison curve $c\big/\mylog(1/\delta)$.}
    \label{fig:conv}
    \end{figure}

We illustrate the rate \eqref{eq:apriori-esti} realized by the parameter choice \eqref{eq:pardel}.
The computations use the finite element package Firedrake \cite{firedrake} in Python and the results are visualized with Firedrake and matplotlib.
The simulation code is made available on GitHub \cite{backward_diffusion_code}.
We solve the backward heat equation \eqref{eq:backward_heat} by the quasi-reversibility method on the time interval $[0,\tst]$ with $\tst = 1$, in one space dimension on $\Omega = (0,\pi)$ and in two space dimensions on $\Omega = (0,\pi)^2$.
Note that the square $(0,\pi)^2$ is not a $C^2$ domain, so in two dimensions the experiments illustrate the method beyond the setting covered by the theorem in Section~\ref{application}.
In order to compute convergence rates we use perturbations of simple known solutions of the heat equation that satisfy homogeneous Dirichlet boundary conditions:
\begin{align*}
u(x,t) &= e^{-t}\sin x && \text{on } (0,\pi), \\
u(x,y,t) &= e^{-2t}\sin x \sin y && \text{on } (0,\pi)^2.
\end{align*}
The corresponding initial states $\ust = \sin x$ and $\ust = \sin x\sin y$ are eigenfunctions of $-\Delta$, with eigenvalues $1$ and $2$.
In particular $\ust \in \mathcal{D}(A^p)$ for every $p$.
We test part~(b) of Theorem~\ref{th:apriori} for the smoothness index $p = 2$, and therefore take $\mynu = p/2 = 1$ in \eqref{eq:pardel}.
The noise levels $\delta$ and the associated values of $\para(\delta)$ are given in Table~\ref{tab:alpha_delta}.
We range the noise level $\delta$ from $10^{-1}$ to $10^{-15}$ in order to stay above the machine accuracy of double precision, about $10^{-15}$, which is the arithmetic used by Firedrake.
\begin{table}[ht]
    \centering
    \caption{Noise levels $\delta$ and the regularization parameters $\para(\delta)$ from \eqref{eq:pardel} for $\tst = a = 1$ and $\mynu = 1$, the choice $\mynu = p/2$ for $p = 2$ in Theorem~\ref{th:apriori}.}
    \label{tab:alpha_delta}
    \setlength{\tabcolsep}{2pt}
    \resizebox{\textwidth}{!}{%
    \begin{tabular}{@{}l*{15}{c}@{}}
      \toprule
      $\delta$ & $10^{-1}$ & $10^{-2}$ & $10^{-3}$ & $10^{-4}$ & $10^{-5}$ & $10^{-6}$ & $10^{-7}$ & $10^{-8}$ & $10^{-9}$ & $10^{-10}$ & $10^{-11}$ & $10^{-12}$ & $10^{-13}$ & $10^{-14}$ & $10^{-15}$ \\
      \midrule
      $\para$ & $0.681$ & $0.325$ & $0.201$ & $0.143$ & $0.110$ & $0.089$ & $0.075$ & $0.064$ & $0.057$ & $0.050$ & $0.045$ & $0.041$ & $0.038$ & $0.035$ & $0.032$ \\
      \bottomrule
    \end{tabular}%
    }
\end{table}
The error reported below is measured in $L^q(\Omega)$ for $q = 5$ to demonstrate that the convergence rate does indeed hold outside of the standard $L^2(\Omega)$ setting.
The terminal state $f$ is obtained by interpolating the exact solution at the final time $\tst$ onto our discrete function space. 
The spatial discretization uses piecewise linear elements on $(0,\pi)$ and bilinear ($Q_1$) elements on a uniform quadrilateral mesh of $(0,\pi)^2$
with $32$ cells in each coordinate direction.
The perturbed terminal datum is given by,
\begin{align*}
f^\delta = f + \frac{\sqrt[5]{15} \;\delta}{\sqrt[5]{16}} \sin(2x) \quad \text{on } (0,\pi), \qquad
f^\delta = f + \frac{\sqrt[5]{225} \;\delta}{\sqrt[5]{256}} \sin(2x)\sin(2y) \quad \text{on } (0,\pi)^2.
\end{align*}
Here $\delta$ is the noise level given in Table~\ref{tab:alpha_delta} and we normalized the function by which we perturb, 
using the fact that
$\norm{\sin(2x)}_{L^5(0,\pi)} = \sqrt[5]{16/15}$ in one space dimension and $\norm{\sin(2x)\sin(2y)}_{L^5((0,\pi)^2)} = \sqrt[5]{256/225}$ in two space dimensions.
Time is discretized with the fixed step $\Delta t = 0.01$, hence $100$ steps, for every $\delta$.
From the terminal datum we march in the reversed time $\tau = \tst - t$ by the explicit Euler method.
Each step solves the homogeneous Dirichlet problem $(I - \para\Delta)\phi = v$ in the weak form
\begin{align*}
(\phi,\psi) + \para\,(\nabla\phi,\nabla\psi) = (v,\psi),
\end{align*}
and updates the state by $v_{\mathrm{new}} = v - \Delta t\, \Delta\phi$.
This is a discretized form of the method of quasi-reversibility $\partial_t v_\para - \Delta(I - \para\Delta)^{-1} v_\para = 0$.
Figure~\ref{fig:num_sol_1d} shows the one-dimensional experiment.
At $\delta = 10^{-1}$ the perturbation $\sin(2x)$ is visible in the terminal datum 
and the recovered initial state varies significantly from $\sin x$.
For the smaller noise levels shown, the recovery approaches $\ust$.
Figure~\ref{fig:num_sol_2d} visualizes the two-dimensional experiment.
\begin{figure}[!htbp]
    \centering
    \begin{subfigure}{0.8\linewidth}
        \centering
        \includegraphics[width=\linewidth]{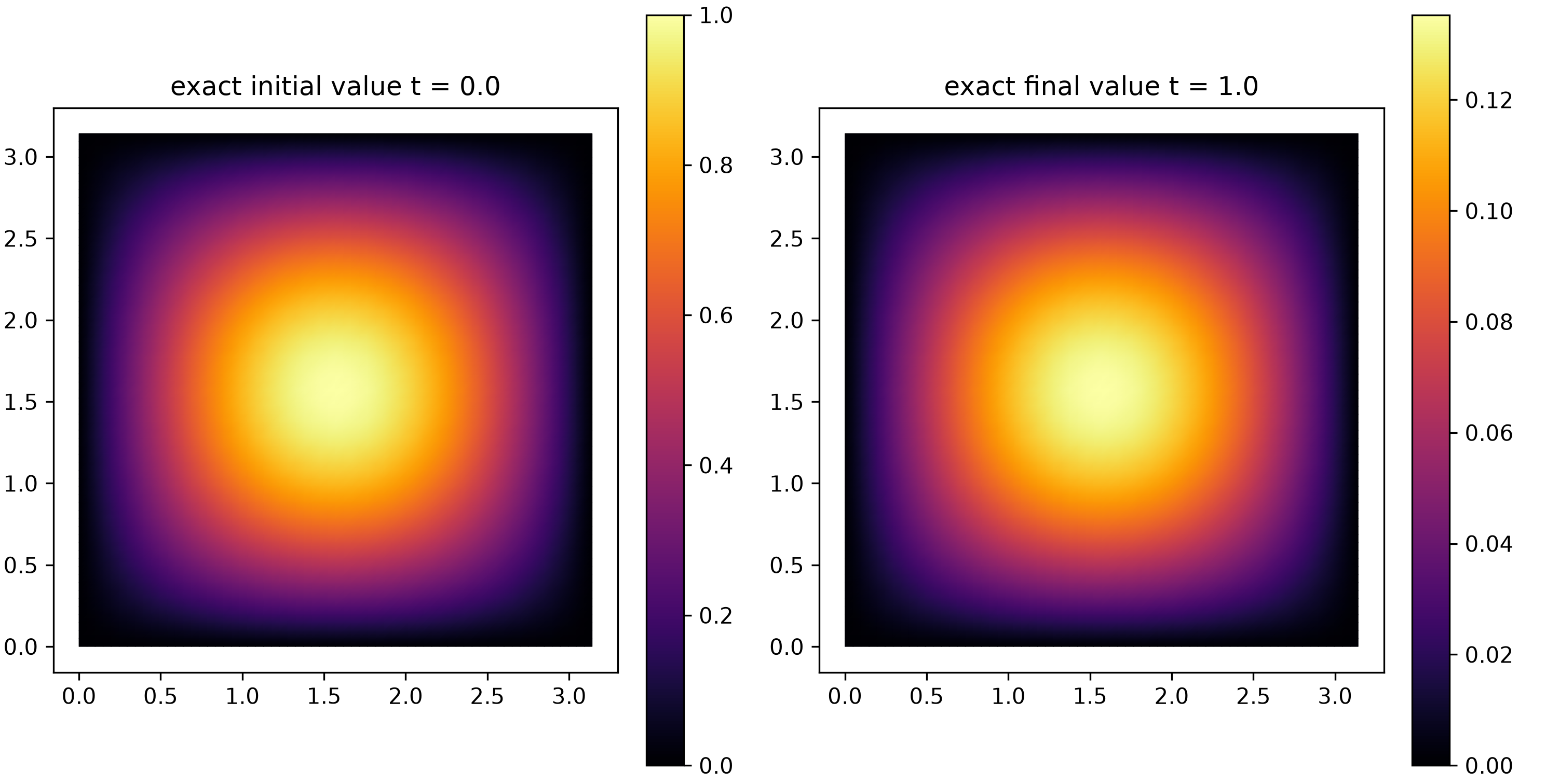}
        \caption{Exact initial state $\ust$ and interpolated terminal state $f$.}
        \label{fig:num_sol_2d_exact}
    \end{subfigure}\\[0.1em]
    \begin{subfigure}{0.8\linewidth}
        \centering
        \includegraphics[width=\linewidth]{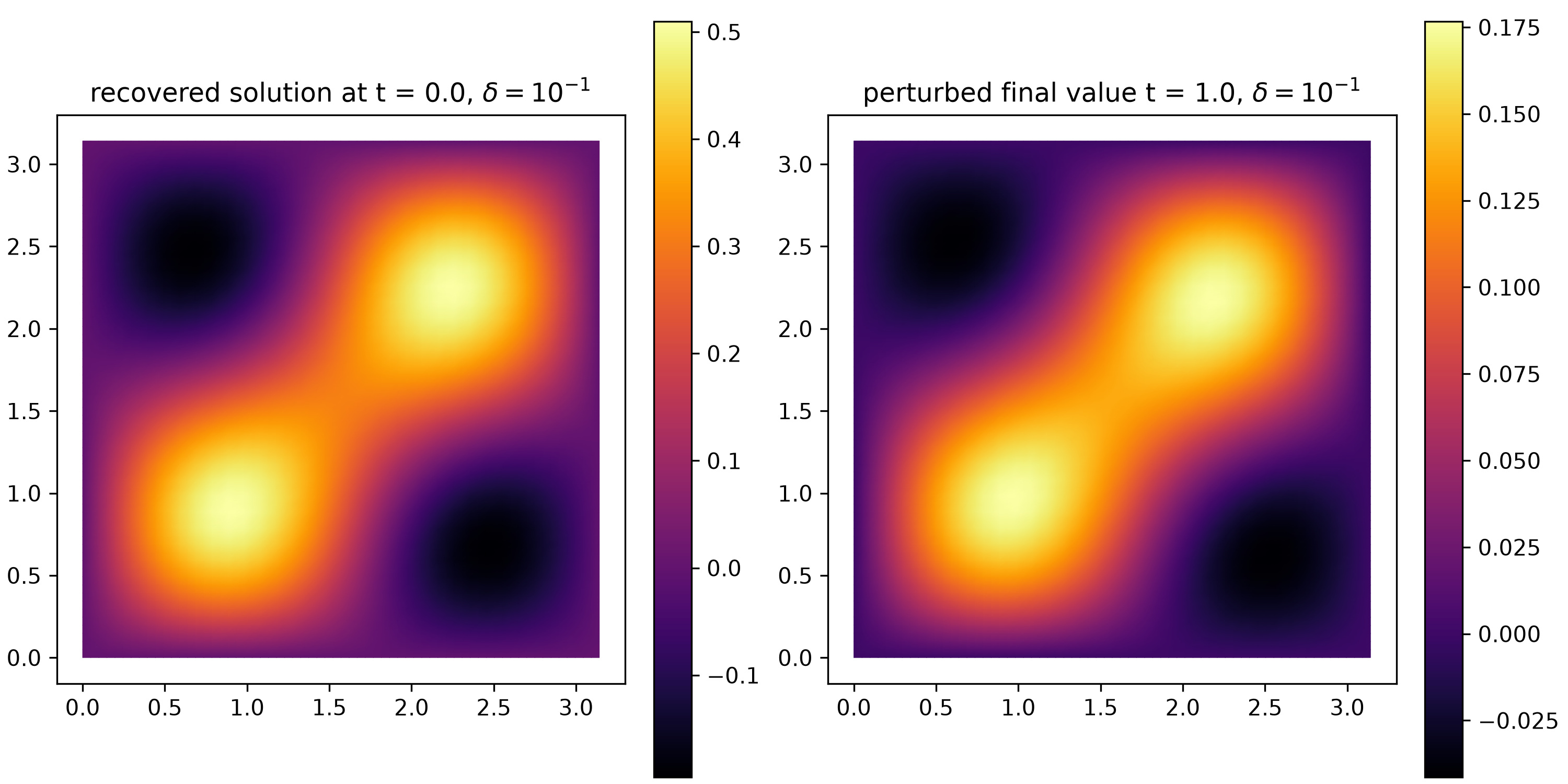}
        \caption{Recovery at $t = 0$ and perturbed terminal datum for $\delta = 10^{-1}$.}
        \label{fig:num_sol_2d_d1}
    \end{subfigure}
    \caption{Two-dimensional quasi-reversibility experiment on $(0,\pi)^2$.}
    \label{fig:num_sol_2d}
\end{figure}
\begin{figure}[!htbp]
    \ContinuedFloat
    \centering
    \begin{subfigure}{0.8\linewidth}
        \centering
        \includegraphics[width=\linewidth]{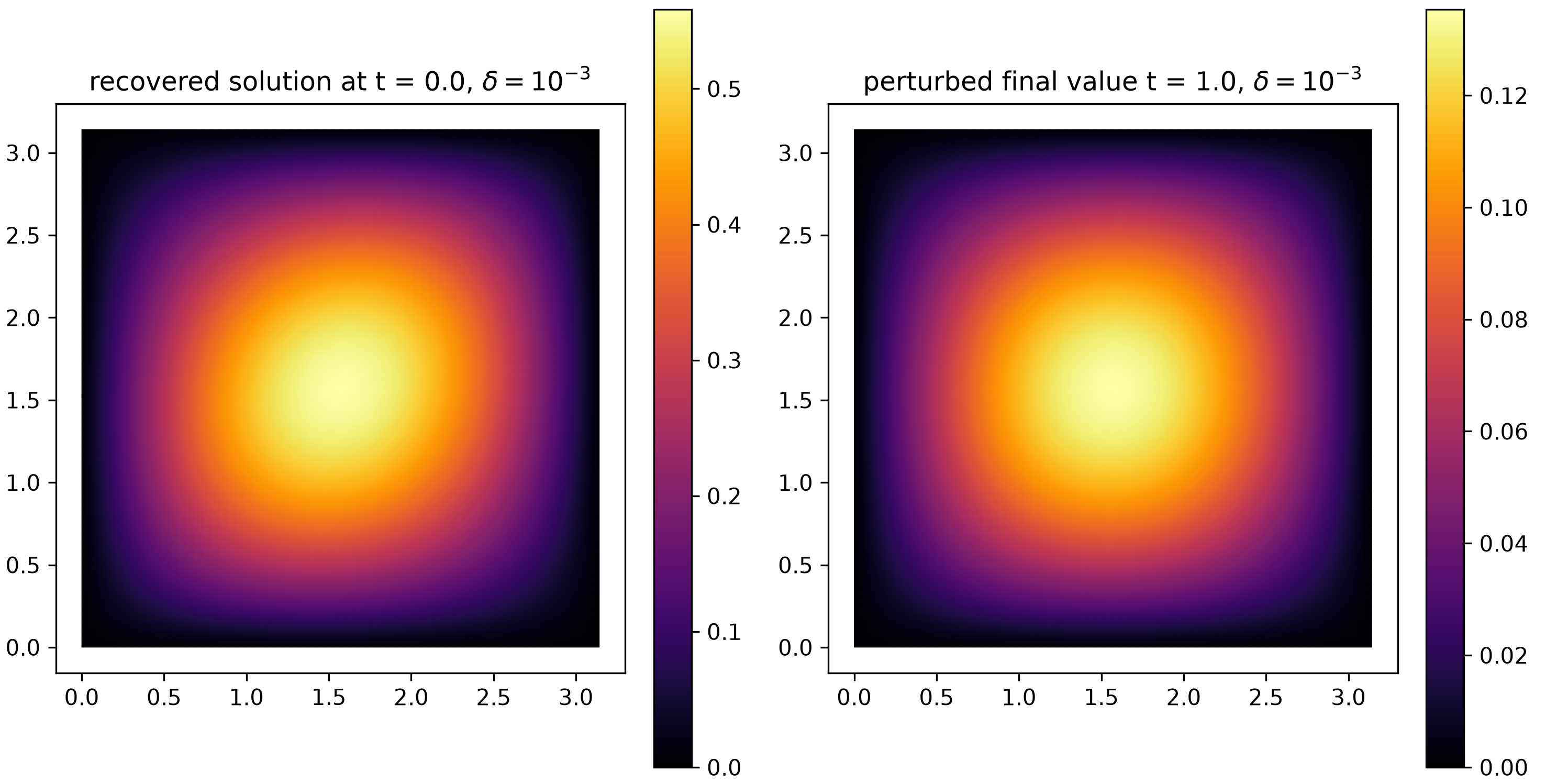}
        \caption{Recovery at $t = 0$ and perturbed terminal datum for $\delta = 10^{-3}$.}
        \label{fig:num_sol_2d_d3}
    \end{subfigure}\\[0.1em]
    \begin{subfigure}{0.8\linewidth}
        \centering
        \includegraphics[width=\linewidth]{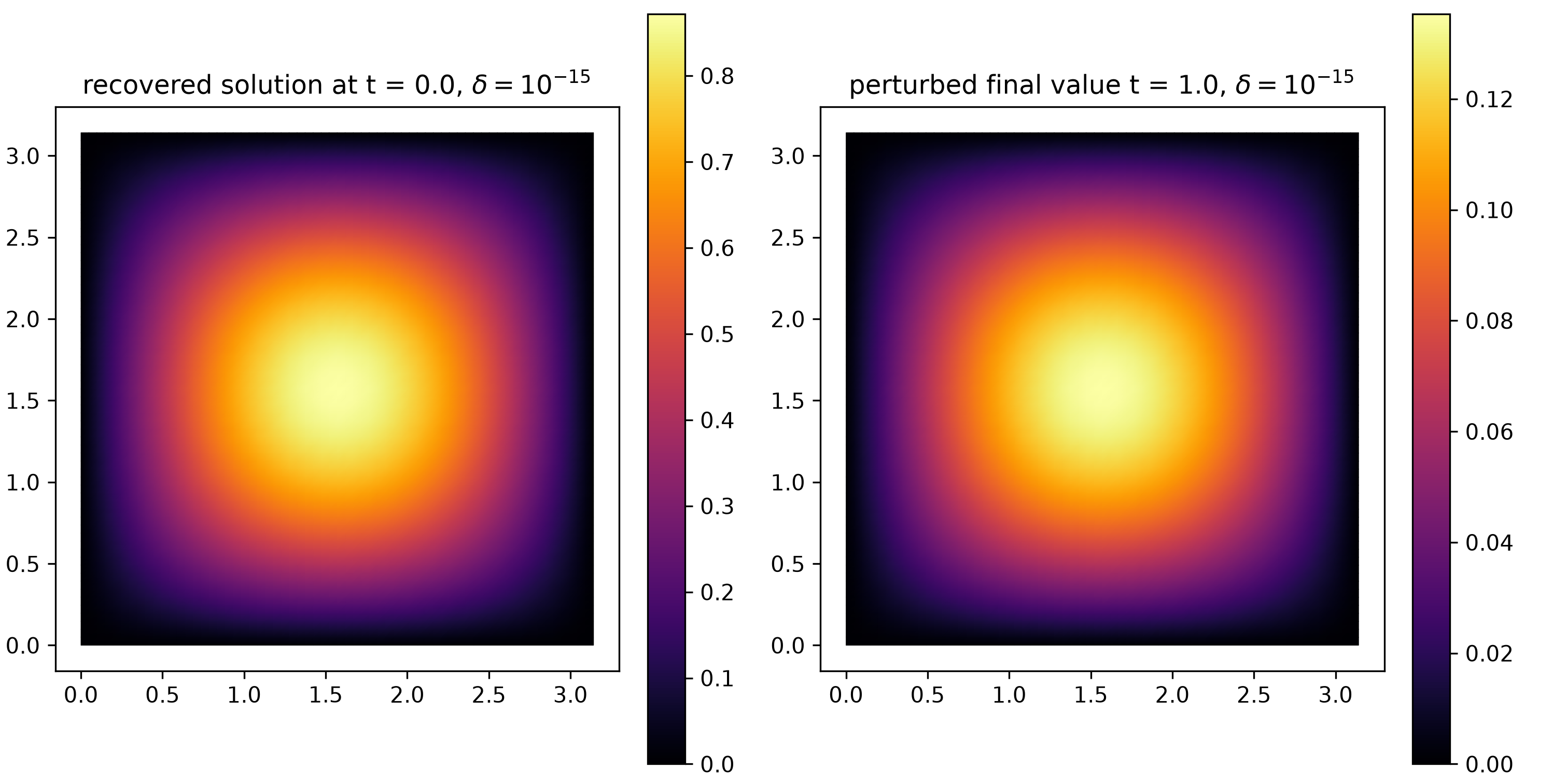}
        \caption{Recovery at $t = 0$ and perturbed terminal datum for $\delta = 10^{-15}$.}
        \label{fig:num_sol_2d_d15}
    \end{subfigure}
    \caption{Two-dimensional quasi-reversibility experiment on $(0,\pi)^2$ (continued).}
\end{figure}
Figure~\ref{fig:num_sol_2d_exact} contains $\ust$ and the interpolated terminal state $f$.
Figures~\ref{fig:num_sol_2d_d1}, \ref{fig:num_sol_2d_d3} and \ref{fig:num_sol_2d_d15} show the recovered initial state and the perturbed terminal datum for $\delta = 10^{-1}$, $10^{-3}$ and $10^{-15}$.
At $\delta = 10^{-1}$ the perturbation $\sin(2x)\sin(2y)$ dominates both the datum and the reconstruction, while for the smaller noise levels the recovery approaches $\ust$.
Figure~\ref{fig:conv} compares the computed $L^5(\Omega)$ error with the curve $c\big/\mylog(1/\delta)$ for $c = 1.2$ in one space dimension and $c = 4.6$ in two space dimensions.
These prefactors are chosen so that the curve can be compared with the computed error.
Theorem~\ref{th:apriori} guarantees that some finite constant $c$, depending on $\ust$ and independent of $\delta$, exists, and the proof does not evaluate it.
In one space dimension the computed error follows this curve over the whole range of $\delta$.
In two space dimensions the value $c = 4.6$ lies above the error.

\section{Appendix}
\label{appendix}
In this section we present the proofs omitted in the main part of the present paper.

\bigskip \noindent
\proofof{Theorem \ref{thm:sector_extension}} This follows from a Neumann series argument similar to \cite[Prop.~2.1.1]{Haase[06]}.
We first show that the open sector $\oSec{\pi/2 + \varepsilon}$ is contained in the resolvent set of $-B$.
This follows from the fact that for all $\lambda \in \clSec{\pi/2}\backslash\{0\} \subseteq \rho(-B)$, the distance to the spectrum of $-B$ is at least $|\lambda|/M$, 
since by \cite[Prop.~A.2.3]{Haase[06]} it holds 
\begin{align}
\label{eq:dist_sigma}
    \mathrm{dist}(\lambda, \sigma(-B)) \geq \norm{(\lambda + B)^{-1}}^{-1} = \norm{\lambda^{-1} (I + \lambda^{-1}B)^{-1}}^{-1} \geq \frac{|\lambda|}{M}.
\end{align}
Note that for $ 0 \neq \lambda \in \clSec{\pi/2}$ we also have $\lambda^{-1} \in \clSec{\pi/2} $.
Now for any $ \lambda \in \oSec{\pi/2+\varepsilon}$, let $ \mu := \lambda^{-1} $.
For $|\arg\mu| \leq \pi/2$, by assumption we have $\mu \in \rho(-B)$ and 
\[
    \norm{(I + \mu B)^{-1}} \leq M \leq \frac{M}{1-\sin(\varepsilon)M}
\]
holds.
Otherwise, for $\mu = r \cos\varphi + i r \sin\varphi$ with $|\arg\mu| = |\varphi| \in (\pi/2, \pi/2 + \varepsilon)$, we choose $\lambda_\mu = i r /\sin\varphi$ which lies in $\clSec{\pi/2} \setminus \{0\} \subseteq \rho(-B)$. Then
\begin{align*}
    |\mu - \lambda_\mu| &= |r \cos\varphi + i r \sin\varphi - i r /\sin\varphi| = \left| r \frac{\cos\varphi}{\sin\varphi} \; \left(\sin\varphi +  \frac{i (\sin^2\varphi - 1)}{\cos\varphi} \right)\right| \\ 
    &=  \left| r \frac{\cos\varphi}{\sin\varphi} \; \left(\sin\varphi - i \cos\varphi \right)\right|
    = r \left| \frac{\cos\varphi}{\sin\varphi} \right| = |\lambda_\mu| |\cos\varphi| \\
    &< |\lambda_\mu| \sin\varepsilon <  \frac{|\lambda_\mu|}{ M },
\end{align*}
and thus $ \mu \in \rho(-B) $, cf.~(\ref{eq:dist_sigma}).
The resolvent can be estimated via a Neumann series \cite[Prop.~A.2.3]{Haase[06]},
\begin{align*}
    \norm{(I + \mu^{-1} B)^{-1}}
    &= 
   |\mu| \norm{(\mu + B)^{-1}} 
   = |\mu| \left \| \sum_{k=0}^\infty (\lambda_\mu - \mu)^k (\lambda_\mu + B)^{-(k+1)} \right \|\\
    &\leq
    |\mu| \sum_{k=0}^\infty \frac{|\lambda_\mu - \mu|^k}{|\lambda_\mu|^{k+1}} M^{k+1}
    =
    \frac{|\mu|}{|\lambda_\mu|} \sum_{k=0}^{\infty} \frac{|\lambda_\mu - \mu|^k}{|\lambda_\mu|^{k}} M^{k+1}\\
    &\leq
    \frac{|\mu|}{|\lambda_\mu|} M \sum_{k=0}^{\infty} \big( \sin(\varepsilon) M \big)^{k}
    =
        \frac{|\mu|}{|\lambda_\mu|} \frac{M}{1 - \sin(\varepsilon) M}
    \leq
        \frac{M}{1 - \sin(\varepsilon) M},
\end{align*}
where convergence of the series follows from the geometric series since $\sin(\varepsilon) M < 1$, and in addition we have used the fact that $|\mu|/|\lambda_\mu| \leq 1$.
\proofofendjump

\noindent
\proofof{Theorem \ref{th:ealp_bounded}}
    We set $\varepsilon = \arcsin(1/(2M))$ and for $t > 0$ we define the contour $\gamma_r \subseteq \clSec{\pi/2 + \varepsilon/2} \subseteq \oSec{\pi/2 + \varepsilon}$ going from $+\infty e^{-i (\pi/2 + \varepsilon/2)}$ to $+\infty e^{i (\pi/2 + \varepsilon/2)}$,
    more precisely, we choose $r = 1/t$ and then take the contour
    \begin{align*}
        \gamma_r = \gamma_{r, 1} \cup \gamma_{r, 2} \cup \gamma_{r, 3}  \quad \text{with} \quad \begin{cases}
            \gamma_{r, 1} = \{ -\rho e^{-i (\pi/2 + \varepsilon/2)} : -\infty \leq \rho \leq -r \}\\
            \gamma_{r, 2} = \{ r e^{i \varphi} : -(\pi/2 + \varepsilon/2)  \leq \varphi \leq \pi/2 + \varepsilon/2 \}\\
            \gamma_{r, 3} = \{ \rho e^{i (\pi/2 + \varepsilon/2)} : r \leq \rho \leq \infty \}.
        \end{cases}
    \end{align*}
    We then have 
    \begin{align*}
        S(t) =  \frac{1}{2\pi i} \int_{\gamma_r} e^{\mu t} R(\mu, -B) \diff \mu
        = \frac{1}{2\pi i} \sum_{j = 1}^3 \int_{\gamma_{r, j}} e^{\mu t} R(\mu, -B) \diff \mu.
    \end{align*}
    This integral is independent of the choice of the contour.
    With the help of the resolvent estimate for $B$ from Corollary~\ref{cor:sector_extension_bound}
    \begin{align*}
        \norm{(I + \lambda B)^{-1}} \leq 2M \ \textup{ for each } \ \lambda \in \oSec{\pi/2 + \varepsilon},
    \end{align*}
    we can bound the integral over the contour $\gamma_{r, i}$ by a constant.
    We first note that for $\mu \in \gamma_{r, 1}$ we have $|\arg \mu| = \pi/2 + \varepsilon/2$ and thus
    \begin{align*}
        |e^{\mu t}| = e^{\RP (\mu t)} = e^{t \RP \mu} = e^{|\mu| t \cos(\pi/2 + \varepsilon/2)} = e^{- |\mu| t \sin (\varepsilon/2)}.
    \end{align*}
    We now use this identity for $|e^{\mu t}|$ to bound the integral over $\gamma_{r, 1}$:
    \begin{align*}
        \bnorm{\int_{\gamma_{r, 1}} e^{\mu t} R(\mu, -B) \diff \mu}
        &=
            \bnorm{ \int_{-\infty}^{-1/t} e^{\gamma_{r,1}(\rho) t} R(\gamma_{r,1}(\rho), -B) \gamma_{r,1}'(\rho) \diff \rho }\\
            &\leq
                \int_{-\infty}^{-1/t}
                    e^{- |\gamma_{r,1}(\rho)| t \sin (\varepsilon/2)}
                    \underbrace{\| R(\gamma_{r,1}(\rho), -B) \|}_{\leq 2M/|\gamma_{r,1}(\rho)|}
                    \underbrace{|\gamma_{r,1}'(\rho)|}_{= 1}
                \diff \rho\\
            & \le
            \int_{-\infty}^{-1/t}
                e^{\rho t \sin (\varepsilon/2)}
                \frac{2M}{|\rho|}
            \diff \rho
            =
            \int_{1}^{\infty}
            e^{-\rho \sin (\varepsilon/2)}
            \frac{2M}{\rho}
        \diff \rho\\
        &= 2M E_1(\sin (\varepsilon/2)),
    \end{align*}
where $ \gamma_{r,1}(\rho) $ denotes the natural parametrization of $ \gamma_{r,1} $, and $E_1(x)$ is the exponential integral function.
 Its exact value needs to be calculated numerically, but we still find an upper bound since $\sin(\varepsilon/2) = \sin(\varepsilon)/ (2\cos(\varepsilon/2)) = 1/ (4M \cos\varepsilon/2) \geq 1/(4M)$.
    Thus, since the exponential integral is monotonically decreasing, we have $E_1(\sin (\varepsilon/2)) \leq E_1(1/ (4M)) \leq \ln (1 + 4M)$ \cite[Eq.~5.1.20]{abramowitz_stegun}.
    The integral over $\gamma_{r,3}$ can be bounded similarly. For $\gamma_{r,2}$ we have $|e^{\mu t}| \leq e^{|\mu| t} = e$, since $|\mu| t = r t = 1$, and thus
    \begin{align*}
        \bnorm{\int_{\gamma_{r,2}} e^{\mu t} R(\mu,-B) \diff \mu }
        &=
        \bnorm{ \int_{-(\pi/2 + \varepsilon/2)}^{\pi/2 + \varepsilon/2}
            e^{r e^{i \varphi} t} R(r e^{i \varphi}, -B) \; i \, r e^{i \varphi} \diff \varphi }\\
        &\leq
        \int_{-(\pi/2 + \varepsilon/2)}^{\pi/2 + \varepsilon/2}
            e \, \|R(r e^{i \varphi}, -B)\| \frac{1}{t} \diff \varphi\\
        &\leq
        \int_{-(\pi/2 + \varepsilon/2)}^{\pi/2 + \varepsilon/2}
            e \, 2M \frac{t}{t}
        \diff \varphi
        = (\pi + \varepsilon) \; e \,2M
        \leq 4 \pi \; e \,M,
    \end{align*}
    since $\varepsilon = \arcsin(1/(2M)) \in (0, \pi/2)$.
    In total we have
    \begin{align*}
        \|S(t)\| \leq \frac{2}{\pi} M \ln (1 + 4M) + 2 e \,M \leq M(7 + \ln(1 + 4M))
    \end{align*}
    for $t > 0$.
    The estimate for $t = 0$ is trivial since $S(0) = I$.
    This completes the proof of the theorem. \proofofend

\paragraph{AI declaration}
    During the preparation of this work, the authors used various Claude models (Anthropic), including Claude Opus 5.5, as a coding assistant, to help generate figures with TikZ, and to double-check selected computations. All outputs were reviewed and verified by the authors, who take full responsibility for the content and correctness of this publication.

\printbibliography[heading=bibintoc, title={References}]

\end{document}